\documentclass{amsart}

\usepackage[utf8]{inputenc}
\usepackage{amsmath}
\usepackage{amssymb}
\usepackage{mathtools}
\usepackage{mathrsfs}
\usepackage{tikz}
\usepackage{tikz-cd}
\usetikzlibrary{decorations.markings,arrows.meta,quotes}
\usepackage[inline]{enumitem}
\usepackage{color}
\usepackage{booktabs}
\definecolor{linkcolor}{rgb}{0,0,0.6}
\usepackage{amsthm}
\usepackage{multicol}

\usepackage[english]{babel}
\usepackage{csquotes}

\usepackage[colorlinks=true,
pdfstartview=Fit,
linkcolor= linkcolor,
citecolor= linkcolor,
urlcolor= linkcolor,
hyperindex=true,
hyperfigures=false]
{hyperref}

\usepackage{orcidlink}

\newtheorem{introtheorem}{Theorem}

\newtheorem{theorem}{Theorem}[section]
\newtheorem{proposition}[theorem]{Proposition}
\newtheorem{lemma}[theorem]{Lemma}
\newtheorem{corollary}[theorem]{Corollary}
\theoremstyle{definition}

\theoremstyle{remark}
\newtheorem{remark}[theorem]{Remark}

\numberwithin{equation}{section}

\title[Automorphisms of Coxeter varieties]{Automorphisms of Coxeter varieties}
\author{Joseph Muller\,\orcidlink{0000-0002-1546-0910}}\thanks{National Center for Theoretical Sciences, National Taiwan University, No. 1, Sec. 4, Roosevelt Rd., Taipei, Taiwan, muller@ncts.ntu.edu.tw}
\date{}
\hypersetup{pdftitle={Automorphisms of Coxeter varieties},
 pdfauthor={Joseph Muller}}

\begin{document}

\begin{abstract}
Let $G$ be a connected reductive group with an $\mathbb F_q$-structure given by a Frobenius morphism $F$, and let $c$ be a Coxeter element for $(G, F)$. Under the hypothesis that the absolute Dynkin diagram of $G$ contains no edge of multiplicity $q$, we prove that the automorphism group of the Deligne-Lusztig variety $X_G(c)$, over any extension of its natural field of definition, is isomorphic to a semi-direct product $G_{\mathrm{ad}}^F \rtimes \Omega_{F, c}$. The group $\Omega_{F, c}$ consists of the automorphisms of the absolute Dynkin diagram commuting with $F$ and fixing $c$. This generalizes a theorem of Rémy, Thuillier and Werner on the Drinfeld half-space over finite fields. We also provide a counter example with $\mathrm{Sp}_4$ over $\mathbb F_2$, in which case the Dynkin diagram contains an edge of multiplicity $q = 2$. For arbitrary $q$, we also prove that every dominant generically separable endomorphism is an automorphism, and that the only $G^F$-equivariant automorphism is the identity.
\end{abstract}

\maketitle

\tableofcontents

\section*{Introduction}

In 1968, Macdonald formulated a structuring conjecture on the representation theory of finite groups of Lie type. More precisely, let $q$ be a power of a prime $p$ and let $G$ be a connected reductive group over $k \coloneq \overline{\mathbb F_p}$ with an $\mathbb F_q$-structure given by a Frobenius morphism $F : G \to G$. Macdonald conjectured that each pair $(T, \theta)$ consisting of an $F$-stable maximal torus $T$ of $G$ and a character $\theta$ of the finite group $T^F$ in general position should naturally determine an irreducible representation of $G^F$. In their foundational paper \cite{deligne_representations_1976} published in 1976, Deligne and Lusztig proved this conjecture by means of the $\ell$-adic cohomology of certain algebraic varieties, now called \textit{Deligne-Lusztig varieties}. In fact these varieties arise as a far-reaching generalization of a construction of Drinfeld for $\mathrm{SL}_2$. For an arbitrary character $\theta$ of $T^F$, they constructed a virtual representation $R_T^{\theta}$ of $G^F$ and proved that it is irreducible up to sign whenever $\theta$ is in general position. Moreover every irreducible representation of $G^F$ occurs in at least one of these virtual representations, see \cite{deligne_representations_1976} Proposition 7.4 and Corollary 7.7.

Let $\mathcal B(G)$ denote the full flag variety of $G$, namely the variety of Borel subgroups of $G$. Deligne-Lusztig varieties are naturally defined as locally closed subvarieties of $\mathcal B(G)$ as follows. To each element $w$ of the Weyl group $W$ of $G$ we associate
\begin{equation*}
    X_G(w) \coloneq \{B \in \mathcal B(G) \mid \mathrm{pos}(B, F(B)) = w\} \hookrightarrow \mathcal B(G),
\end{equation*}
where $\mathrm{pos}$ denotes the relative position of two Borel subgroups. The group $G^F$ acts on $X_G(w)$ via $g\cdot B = gBg^{-1}$.

When $w = c$ is a Coxeter element for $(G, F)$, which means that $c$ can be written as the product, in any order, of exactly one simple reflection for each orbit of the Frobenius, the resulting Deligne-Lusztig variety $X_G(c)$ is called a \textit{Coxeter variety} for $(G, F)$. The most well-known example of Coxeter variety is the Drinfeld half-space $\Omega_{\mathbb F_q}^{n-1}$ over finite fields, which is classically defined as the complement in $\mathbb P^{n-1}$ of all the $\mathbb F_q$-rational hyperplanes. In fact we have $\Omega_{\mathbb F_q}^{n-1} \simeq X_G(c)$ where we take $G = \mathrm{GL}_n$ with the split Frobenius morphism $F: (g_{ij})_{i,j} \mapsto (g_{ij}^q)_{i,j}$ and $c = s_1 \cdots s_{n-1}$ with the usual numbering of the simple reflections in type $A_{n-1}$. It turns out that Coxeter varieties in general play an essential role in Deligne-Lusztig theory, and they were extensively studied by Lusztig in \cite{lusztigCoxeterOrbitsEigenspaces1976a}. For instance, any two Coxeter varieties for the same pair $(G, F)$ are universally homeomorphic, and their $\ell$-adic cohomology is known degree-by-degree for all the classical groups. 

In this paper we are interested in computing the automorphism group of Coxeter varieties. In the case of the Drinfeld half-space this question was settled by Rémy, Thuillier and Werner in \cite{remy_automorphisms_2013}. More precisely, they proved that for every field extension $K/\mathbb F_q$, the natural action of $\mathrm{PGL}_n(\mathbb F_q)$ induces an isomorphism
\begin{equation*}
    \mathrm{PGL}_n(\mathbb F_q) \xrightarrow{\sim} \mathrm{Aut}_K(\Omega_{\mathbb F_q}^{n-1} \otimes_{\mathbb F_q} K).
\end{equation*}
Our main theorem generalizes this result to all the Coxeter varieties for any pair $(G, F)$ under a mild hypothesis on $q$.

\medskip
\noindent\textbf{Main result.} We fix a Coxeter element $c$ for $(G, F)$ and we write $X \coloneq X_G(c)$ for the associated Coxeter variety. The action of $G^F$ on any Deligne-Lusztig variety naturally factors through $G_{\mathrm{ad}}^F$ where $G_{\mathrm{ad}} \coloneq G/Z(G)$. Let $\Omega_{F, c}$ be the group of automorphisms of the absolute Dynkin diagram of $G$ which fix $c$ and commute with $\phi$. Here $\phi$ denotes the automorphism of the Dynkin diagram induced by $F$. Given an $F$-stable pinning of $G_{\mathrm{ad}}$, any such automorphism lifts to an automorphism of $G_{\mathrm{ad}}$ which commutes with $F$. This defines natural actions of $\Omega_{F, c}$ on $G_{\mathrm{ad}}^F$ and on $X$, see Subsection \ref{subsec:natural-actions} for more details.

Let $d = \mathrm{ord}(\phi) \geq 1$ and let $k_0 \coloneq \mathbb F_{q^d}$ denote the natural field of definition of $X$. We write $X_0$ for the model of $X$ over $k_0$ as in Subsection \ref{subsec:compactification}. For any field extension $K/k_0$ we write $X_{0, K} \coloneq X_0 \otimes_{k_0} K$.

\begin{introtheorem}[Theorem \ref{thm:main}]\label{intro:main}
    Suppose that no edge of the absolute Dynkin diagram of $G$ has multiplicity $q$. For every field extension $K/k_0$ the natural action induces an isomorphism
    \begin{equation*}
        G_{\mathrm{ad}}^F \rtimes \Omega_{F, c} \xrightarrow{\sim} \mathrm{Aut}_K(X_{0, K}).
    \end{equation*}
\end{introtheorem}

The hypothesis is automatic for $q > 3$. In fact, it only excludes double edges for $q = 2$ and triple edges for $q = 3$. In the case of the Drinfeld half-space, the group $\Omega_{F, c}$ is trivial and we recover \cite{remy_automorphisms_2013} Theorem 1.1 for every $q$.

In general even for a fixed pair $(G, F)$, the group $\Omega_{F, c}$ may vary depending on the choice of the Coxeter element $c$. In Section \ref{sec:diagram-groups} we classify all the possible groups $\Omega_{F, c}$ up to isomorphism and explain how to compute them for a given $c$, without any restriction on $q$.

The hypothesis on $q$ can not be omitted in general, and we offer a counter example when it fails. Take $G = \mathrm{Sp}_4$ with split Frobenius over $\mathbb F_2$. We number the simple roots so that $\alpha_1$ is short and $\alpha_2$ is long, and we write $s_i = s_{\alpha_i}$ for the associated simple reflections. There are only two different Coxeter elements, namely $s_1s_2$ and $s_2s_1$. Besides $G_{\mathrm{ad}}^F \simeq \mathfrak S_6$ and $\Omega_{F, c} = 1$ for both Coxeter elements. In Section \ref{sec:c2-counterexample} we prove that
\begin{equation*}
    \mathrm{Aut}_k(X_G(s_1s_2)) \simeq \mathfrak S_6, \qquad
    \mathrm{Aut}_k(X_G(s_2s_1)) \simeq \mathrm{Aut}(\mathfrak S_6).
\end{equation*}
Thus for $s_2s_1$ the image of $G_{\mathrm{ad}}^F$ has index two in the automorphism group.

\medskip
\noindent\textbf{Extension and descent of automorphisms.} To prove their theorem in the case of the Drinfeld half-space in \cite{remy_automorphisms_2013}, Rémy, Thuillier and Werner introduce the ``wonderful compactification'' $\overline{\Omega}_{\mathbb F_q}^{n-1}$ if $\Omega_{\mathbb F_q}^{n-1}$, which is classically constructed by blowing-up $\mathbb P^{n-1}$ successively at all the $\mathbb F_q$-points, then at the strict transform of all the $\mathbb F_q$-lines, then $\mathbb F_q$-planes and so on. They use Berkovich analytic geometry to prove that any automorphism of $\Omega_{\mathbb F_q}^{n-1}$ extend to $\overline{\Omega}_{\mathbb F_q}^{n-1}$, then they use intersection theory and the geometry of the successive blow-ups to show that these automorphisms descend to $\mathbb P^{n-1}$.

Our proof is somewhat similar although it is entirely algebraic. The Zariski closure $\overline X$ of $X$ in $\mathcal B(G)$ is a smooth compactification of $X$ and its boundary $D = \overline X \setminus X$ is a divisor with simple normal crossings. In fact, in the Drinfeld case the closure $\overline X$ is isomorphic to the wonderful compactification $\overline{\Omega}_{\mathbb F_q}^{n-1}$ used in \cite{remy_automorphisms_2013}, see for instance \cite{langer_birational_2019} Proposition 7.1. Both $\overline X$ and $D$ are defined over $k_0$ and we denote their respective $k_0$-models by $\overline X_0$ and $D_0$. For any field extension $K/k_0$, we also write $\overline X_{0, K}$ and $D_{0, K}$ for the base changes. In order to prove that any $K$-automorphism of $X_{0, K}$ extends to $\overline X_{0, K}$, we use an argument of Langer, namely \cite{langer_birational_2019} Lemma 6.4, which is based on an idea of Esnault and Srinivas. The key ingredient to apply this Lemma is Hansen's canonical bundle formula in \cite{hansen_canonical_1999} Proposition 1, which implies that the line bundle $\omega_{\overline X}(D)$ is ample, and we adapt Langer's argument so that it works over any field extension $K/k_0$.

The irreducible components of $D$ are all defined over $k_0$ and they correspond to the maximal proper $F$-stable parabolic subgroups of $G$. Such parabolic subgroups constitute the vertices of the rational spherical building $\mathscr B(G, F)$. Moreover, a set of vertices spans a simplex if and only if the corresponding irreducible components of $D$ have intersect non trivially. Thus for every field extension $K/k_0$, if we write $\mathrm{Aut}_K(\overline X_{0, K}, D_{0, K})$ for the group of $K$-automorphisms of $\overline X_{0, K}$ preserving $D_{0, K}$, we have two natural homomorphisms
\begin{equation*}
    \mathrm{Aut}_K(X_{0, K}) \xleftarrow{\mathrm{res}} \mathrm{Aut}_K(\overline X_{0, K}, D_{0, K}) \xrightarrow{\rho} \mathrm{Aut}(\mathscr B(G, F)),
\end{equation*}
where $\mathrm{res}$ is given by restriction to $X_{0, K}$ and $\rho$ is induced by the action on the irreducible components of $D_{0, K}$. We obtain the following two results for arbitrary $q$.

\begin{introtheorem}[Theorem \ref{thm:building-descent}] \label{intro:building-descent}
    For every field extension $K/k_0$, the homomorphism $\mathrm{res}$ is an isomorphism and $\rho$ is injective. In particular $\mathrm{Aut}_K(X_{0, K})$ is finite. Moreover, every $K$-automorphism of $X_{0, K}$ is defined over $k_0$.
\end{introtheorem}

\begin{introtheorem}[Theorem \ref{thm:rigidity}]
\label{intro:rigidity}
    Let $K/k_0$ be a field extension. Every dominant generically separable $K$-endomorphism of $X_{0, K}$ is an automorphism. The only $G^F$-equivariant $K$-automorphism of $X_{0, K}$
    is the identity.
\end{introtheorem}

For the Drinfeld half-space, the extension and descent assertions of Theorem \ref{intro:building-descent} follow from \cite{remy_automorphisms_2013}. On the other hand, Theorem \ref{intro:rigidity} generalizes Langer's result on endomorphisms, see \cite{langer_birational_2019} Corollary 6.5, and Junger's result on equivariant automorphisms, see \cite{junger_cohomologie_2022} Lemma 11.1.

By Theorem \ref{intro:rigidity} a $G^F$-equivariant isomorphism from $X_{0, K}$ to a given $K$-variety with a $G^F$-action is unique whenever it exists. If it exists over a separable closure of $K$, it descends to $K$, see Corollary \ref{cor:equivariant-descent}.

\medskip
\noindent\textbf{Automorphisms of $\mathscr B(G, F)$.} Theorem \ref{intro:building-descent} reduces the proof of Theorem \ref{intro:main} to determining which automorphisms of $\mathscr B(G, F)$ are induced by automorphisms of $(\overline X, D)$. While the building is independent of $c$, the geometry of $\overline X$, and in particular that of the strata obtained by intersecting irreducible components of $D$, does depend on the choice of $c$. For simplicity, let us explain the argument in the case where $G$ is adjoint and absolutely simple of relative semisimple rank at least two. The case of relative rank one is treated separately.

Let $a \in \mathrm{Aut}_k(\overline X, D)$. By a theorem of Tits, the automorphism $\rho(a)$ of $\mathscr B(G, F)$ is induced by a field automorphism $\tau$ of $\mathbb F_q$ and a ``special isogeny'' $u$ of algebraic groups, see \cite{tits_buildings_1974} Paragraph 5.7.3 and Theorem 5.8.

Suppose for the moment that $u$ is an isomorphism. By studying the restrictions of $a$ to the closures of the one-dimensional strata of $\overline X$, which are isomorphic to projective lines or Hermitian curves by Lemma \ref{lem:rank-one-geometry}, we show as a consequence of Lemma \ref{lem:root-congruence} that $\tau$ is the identity. We then obtain the existence of an element $g \in G^F$ and of an automorphism $\delta$ of the absolute Dynkin diagram commuting with $\phi$ such that
\begin{equation*}
    \rho(a) = g\delta, \qquad \delta(\mathrm{Supp}(c)) = \mathrm{Supp}(c),
\end{equation*}
where $\mathrm{Supp}(c)$ is the support of $c$. It remains to prove that $\delta \in \Omega_{F, c}$, namely that $\delta(c) = c$.

If $\phi \neq 1$ we actually have $\Omega_{F, c} = 1$. Besides, the centralizer of $\phi$ is generated by $\phi$ itself, and therefore $\delta$ is a power of $\phi$. As each $\phi$-orbit meet $\mathrm{Supp}(c)$ in a singleton, we deduce that $\delta = 1$. 

Suppose now $\phi = 1$, namely $G$ is split. We use intersection theory on $\overline X$ to recover the order in which the simple reflections occur in $c$. We fix a reduced expression $c = s_1\cdots s_r$ and we write $\alpha_i$ for the simple root corresponding to $s_i$. For $i \neq j$ let $P \subseteq P'$ be rational parabolic subgroups of $G$ of types $\{s_i\}$ and $\{s_i, s_j\}$ respectively. The closures of the corresponding strata in $\overline X$ are a curve $\overline{C_P}$ contained in a surface $\overline{C_{P'}}$. We compute the self-intersection number of this curve in Proposition \ref{prop:normal-degrees} and obtain
\begin{equation*}
    \deg N_{\overline{C_P}/\overline{C_{P'}}} = \begin{cases}
        q \langle \alpha_j, \alpha_i^{\vee} \rangle & \text{if } i < j,\\
        \langle \alpha_j, \alpha_i^{\vee} \rangle & \text{if } i > j.
    \end{cases}
\end{equation*}
Since $\delta$ preserves the Cartan matrix and $a$ preserves these self-intersection numbers, we deduce that $\delta$ preserves the relative order of any two non commuting simple reflections in $c$. Thus $\delta(c) = c$.

It remains to justify our assumption that $u$ is an isomorphism. By \cite{tits_buildings_1974} Paragraph 5.7.3 and Theorem 5.8, the special isogeny $u$ can fail to be an isomorphism only if $G$ is split and its absolute Dynkin diagram contains an edge of multiplicity $p$. In particular, the argument above settles Theorem \ref{intro:main} whenever $p > 3$. In characteristics $2$ and $3$, we use the fact that the nonzero coefficients of the Cartan matrix outside of the diagonal are $-1$, $-2$ or $-3$, the last two occurring only along double and triple edges of the Dynkin diagram respectively. Under the hypothesis of Theorem \ref{intro:main}, $q$ divides none of these integers. We can therefore read off the coefficient $\langle \alpha_j, \alpha_i^{\vee} \rangle$ from $\deg N_{\overline{C_P}/\overline{C_{P'}}}$ alone, by dividing it by the highest possible power of $q$ when it is non zero. Since $a$ preserves the degrees, the bijection of simple roots induced by $u$ preserves the Cartan matrix. This implies that $u$ is an isomorphism, as we explain in Subsection \ref{subsec:building-isomorphisms}.

\medskip
\noindent\textbf{Organization of the paper.} In Section \ref{sec:coxeter-varieties} we recall the construction of $\overline X$ and the description of its strata, we define the group actions and we give the precise statements of our results. Section \ref{sec:building-action} is devoted to the proofs of Theorems \ref{intro:building-descent} and \ref{intro:rigidity}. We compute the intersection numbers in Section \ref{sec:intersection-numbers} and use them in Section \ref{sec:automorphism-group} to prove Theorem \ref{intro:main}. In Section \ref{sec:diagram-groups} we classify the groups $\Omega_{F, c}$. Finally, in Section \ref{sec:c2-counterexample} we discuss the two Coxeter surfaces for $\mathrm{Sp}_4$ over $\mathbb F_2$. We show that the conclusion of Theorem \ref{intro:main} holds for one of these surfaces and fails for the other.

\section{Notation and main results}\label{sec:coxeter-varieties}

Throughout, $k \coloneq \overline{\mathbb F_p}$ and $q = p^f$ with $f \geq 1$. Let $G$ be a connected reductive group over $k$ equipped with a Frobenius morphism $F: G \to G$ inducing an $\mathbb F_q$-structure. A subgroup $H$ of $G$ is called \textit{rational} if it is $F$-stable, namely if $F(H) = H$. In this case we write $H^F$ for the subgroup of $h \in H$ such that $F(h) = h$. Fix a rational Borel subgroup $B$ and a rational maximal torus $T \subset B$. Let $\Phi(G, T)$ be the root system of $G$ with respect to $T$ and write $W \coloneq N_G(T)/T$ for its Weyl group. For each simple root $\alpha$ determined by $B$, let $s_{\alpha} \in W$ be the corresponding reflection. We denote by $\Delta$ the set of these simple reflections, and by $\ell$ and $\leq$ the length function and the Bruhat order on $W$ relative to $\Delta$. The Frobenius $F$ permutes the root subgroups and hence induces a permutation $\phi$ of $\Phi(G, T)$ preserving the simple roots. We also write $\phi$ for the induced automorphism of $W$ preserving $\Delta$, so that $\phi(s_{\alpha}) = s_{\phi(\alpha)}$.

\subsection{Coxeter varieties and compactifications}\label{subsec:compactification}

Let us write $r \coloneq |\Delta/\phi|$ for the number of $\phi$-orbits on $\Delta$. This is also the relative semisimple rank of $G$. Recall that an element $c \in W$ is called \textit{a Coxeter element} relative to $(G, F)$ if it can be written as $c = s_1 \cdots  s_r$ for some representatives $s_1, \ldots, s_r \in \Delta$ of the $\phi$-orbits. Throughout, we fix such an expression $c = s_1 \cdots s_r$. Let $\mathcal B(G) \coloneq G/B$ denote the full flag variety of $G$. Under the mapping $gB \mapsto {}^gB \coloneq gBg^{-1}$, $\mathcal B(G)$ is also identified with the variety of Borel subgroups of $G$, and we shall use both descriptions interchangeably. The Bruhat decomposition $G = \bigsqcup_{w \in W} BwB$ allows us to define the relative position of two Borel subgroups
\begin{equation*}
    \mathrm{pos}: \mathcal B(G) \times \mathcal B(G) \to W, \qquad \mathrm{pos}({}^gB, {}^hB) = w,
\end{equation*}
where $w \in W$ is the unique element such that $g^{-1}h \in BwB$. We then define
\begin{equation*}
    X = X_G(c) \coloneq \{B' \in \mathcal B(G) \mid \mathrm{pos}(B', F(B')) = c\}.
\end{equation*}
Then $X$ is called a \textit{Coxeter variety} for $(G, F)$. It is a locally closed subvariety of $\mathcal B(G)$ which is irreducible and smooth of dimension $\ell(c) = r$. Its Bott-Samelson-Demazure-Hansen compactification is
\begin{equation}\label{eq:compactification}
    \overline X \coloneq \left\{ (B_0, \ldots, B_r) \in \mathcal B(G)^{r+1} \ \middle|\ \begin{array}{l}
        \forall 1 \leq i \leq r, \quad \mathrm{pos}(B_{i-1}, B_i) \leq s_i, \\
        \phantom{\forall 1 \leq i \leq r, \quad} B_r = F(B_0)
    \end{array}\right\}.
\end{equation}
The mapping $(B_0, \ldots, B_r) \mapsto B_0$ identifies $\overline X$ with the closure of $X$ in $\mathcal B(G)$, see for instance \cite{hansen_geometry_1999} Theorem 2.3. The variety $\overline X$ is smooth, projective and irreducible of dimension $r$. Furthermore the boundary $D \coloneq \overline X\setminus X$ is a divisor with simple normal crossings. These facts follow from \cite{deligne_representations_1976} Section 9, see also \cite{gortz_deligne-lusztig_2026} Propositions 1.17 and 1.23.

Let $d \coloneq \mathrm{ord}(\phi)$ denote the order of $\phi$ and let $k_0 \coloneq \mathbb{F}_{q^d}$. The $\mathbb{F}_q$-structure on $G$ defined by $F$ induces an $\mathbb{F}_q$-structure on $\mathcal B(G)$. Since $F(BwB) = B\phi(w)B$ for all $w \in W$, we have $\mathrm{pos}(F(B'), F(B'')) = \phi(\mathrm{pos}(B', B''))$ for any two Borel subgroups $B', B''$ of $G$. Thus $F$ induces a map $X = X_G(c) \to X_G(\phi(c))$. Since $\phi^d = 1$, the locally closed subvariety $X$ is stable under $F^d$, thus it is defined over $k_0$, and so are $\overline X$ and $D$. We denote by $X_0$, $\overline X_0$ and $D_0$ the resulting models over $k_0$. For any field extension $K/k_0$, we write $X_{0, K} \coloneq X_0 \otimes_{k_0} K$, and similarly for $\overline X_{0, K}$ and $D_{0, K}$.

We recall some results from \cite{lusztigCoxeterOrbitsEigenspaces1976a} Paragraph 1.17. For $I \subseteq \Delta$, let $P_I$ be the standard parabolic subgroup of type $I$ containing $B$ and let $\Phi_I$ be the subsystem of $\Phi(G, T)$ generated by the simple roots $\alpha$ such that $s_{\alpha} \in I$. Since $F(P_I) = P_{\phi(I)}$, the subgroup $P_I$ is rational if and only if $I$ is $\phi$-stable. For such an $I$, let $c_I$ be the product, in increasing order of $i$, of the simple reflections $s_i$ belonging to $I$. The projection $(B_0, \ldots, B_r) \mapsto B_0$ identifies the locally closed locus
\begin{equation*}
    \left\{ (B_0, \ldots, B_r) \in \overline X \ \middle| \ B_{i-1} = B_i \iff s_i \not \in I \text{ for every } 1 \leq i \leq r \right\}
\end{equation*}
with the Deligne-Lusztig variety $X_G(c_I) \coloneq \{B' \in \mathcal B(G) \mid \mathrm{pos}(B', F(B')) = c_I\}$. For each rational parabolic subgroup $P$ of type $I$, we define
\begin{equation*}
    C_P \coloneq \{B' \in X_G(c_I) \mid B' \subseteq P\}.
\end{equation*}
We identify $G/P_I$ with the variety of parabolic subgroups of type $I$. The projection $G/B \to G/P_I$ restricts to a map $\pi_I: X_G(c_I) \to (G/P_I)^F \simeq G^F / P_I^F$. Indeed, a point $B' = {}^gB \in X_G(c_I)$ is sent to ${}^gP_I$, which is the unique parabolic subgroup of type $I$ containing $B'$, and we have $F({}^gP_I) = {}^gP_I$ since $g^{-1}F(g) \in Bc_IB \subseteq P_I$. For each rational parabolic subgroup $P$ of type $I$ we have $C_P = \pi_I^{-1}(P)$, and we deduce a decomposition 
\begin{equation*}
    X_G(c_I) = \bigsqcup_{P \in (G/P_I)^F} C_P,
\end{equation*}
where each $C_P$ is open and closed in $X_G(c_I)$.

For $P$ a rational parabolic subgroup, let $U_P$ denote its unipotent radical and let $L_P \coloneq P/U_P$ be its Levi quotient equipped with the Frobenius induced by $F$. If $P$ is of type $I$ then the absolute root system of $L_P$ is isomorphic to $\Phi_I$ with simple reflections indexed by $I$. The map $B' \mapsto B'/U_P$ identifies the closed subvariety of Borel subgroups contained in $P$ with $\mathcal B(L_P)$. Under this identification, $C_P$ is isomorphic to the Coxeter variety $X_{L_P}(c_I)$, where the simple reflections of $L_P$ are identified with $I$. In particular, $C_P$ is irreducible. The $C_P$'s are therefore the irreducible components of $X_G(c_I)$.

We write $\overline{C_P}$ for the closure of $C_P$ in $\overline X$. Then $\overline{C_P}$ is likewise identified with the closure of $X_{L_P}(c_I)$ in $\mathcal B(L_P)$. Thus $\overline{C_P}$ is smooth and irreducible of dimension $|I/\phi|$. As $I$ ranges over the $\phi$-stable subsets of $\Delta$, the $C_P$ form a stratification of $\overline X$ with closure relations given by
\begin{equation}
    \overline X = \bigsqcup_P C_P, \qquad \overline{C_P} = \bigsqcup_{Q \subseteq P} C_Q,
\end{equation}
where $P$ and $Q$ range over the rational parabolic subgroups of $G$. In particular, taking $P = G$ we have $C_G = X$.

The irreducible components of $D$ are the $\overline{C_M}$ for $M$ maximal among the proper rational parabolic subgroups of $G$. If $M_1, \ldots, M_a$ are distinct such subgroups, then $\overline{C_{M_1}} \cap \cdots \cap \overline{C_{M_a}} \not = \emptyset$ if and only if the $M_i$'s contain a common rational Borel subgroup. In that case, the $M_i$'s have pairwise distinct types, and the intersection $P = M_1 \cap \cdots \cap M_a$ is a rational parabolic subgroup. Besides, we have
\begin{equation}\label{eq:boundary-intersection}
    \overline{C_{M_1}} \cap \cdots \cap \overline{C_{M_a}} = \overline{C_P}.
\end{equation}
For a rational Borel subgroup $B'$, the stratum $C_{B'} = \{ B' \}$ is a point. When $r>0$, these are precisely the points at which $r$ distinct irreducible components of $D$ meet.

Recall that the \textit{rational spherical building} $\mathscr B(G, F)$ is the finite simplicial complex whose vertices are the maximal proper rational parabolic subgroups of $G$, see  \cite{tits_buildings_1974} Theorem 5.2 and Definition 5.3. A set of vertices is a simplex if its members contain a common rational Borel subgroup. Every proper rational parabolic subgroup $P$ corresponds to the nonempty simplex whose vertices are the maximal proper rational parabolic subgroups containing $P$. If $r > 0$, the maximal simplices correspond to the rational Borel subgroups and have dimension $r-1$. On the other hand, if $r = 0$ then $G$ is a torus and the building is empty. The group $G^F$ acts on $\mathscr B(G, F)$ by conjugation. We write $\mathrm{Aut}(\mathscr B(G, F))$ for the group of simplicial automorphisms of the building.

By \eqref{eq:boundary-intersection}, the assignment $M \mapsto \overline{C_M}$ identifies $\mathscr B(G,F)$ with the incidence complex of the irreducible components of $D$. We write $\mathrm{Aut}_k(\overline X, D)$ for the group of $k$-automorphisms of $\overline X$ preserving $D$. Each such automorphism permutes the irreducible components of $D$ and preserves their incidence relations. This induces a homomorphism
\begin{equation}\label{eq:building-action}
    \mathrm{Aut}_k(\overline X, D) \longrightarrow \mathrm{Aut}(\mathscr B(G, F)).
\end{equation}

\subsection{Conjugation and diagram automorphisms}\label{subsec:natural-actions}

Let $G_{\mathrm{ad}} \coloneq G/Z(G)$ denote the adjoint group of $G$ and let us write $F$ for its induced Frobenius morphism. Let $B_{\mathrm{ad}}$ and $T_{\mathrm{ad}}$ be the images of $B$ and $T$ in $G_{\mathrm{ad}}$. By pulling back along $T \to T_{\mathrm{ad}}$, we can identify $\Phi(G_{\mathrm{ad}}, T_{\mathrm{ad}})$ with $\Phi(G, T)$. This identification carries the simple roots determined by $B_{\mathrm{ad}}$ to those determined by $B$. The quotient map also induces an isomorphism $\mathcal B(G) \simeq \mathcal B(G_{\mathrm{ad}})$. Under theese identifications, the conjugation action of $G_{\mathrm{ad}}^F$ on $\mathcal B(G)$ preserves $X$, its closure $\overline X$ and the divisor $D$, and it is compatible with the action of $G^F$ through the map $G^F \to G_{\mathrm{ad}}^F$. 

For each simple root $\alpha$, let $U_{\alpha, \mathrm{ad}} \subset G_{\mathrm{ad}}$ be the corresponding root subgroup. A \textit{pinning} of $G_{\mathrm{ad}}$ extending the pair $(B_{\mathrm{ad}}, T_{\mathrm{ad}})$ consists of a family of isomorphisms $x_{\alpha}: \mathbb{G}_a \xrightarrow{\sim} U_{\alpha, \mathrm{ad}}$ for each simple root $\alpha$. We choose an $F$-stable pinning, meaning that
\begin{equation*}
    F(x_{\alpha}(u)) = x_{\phi(\alpha)}(u^q),
\end{equation*}
for all simple roots $\alpha$ and $u \in k$. 

We write $\mathrm{Aut}(\Delta)$ for the automorphisms of the based root datum of $G_{\mathrm{ad}}$. Equivalently, these are the permutations of the simple roots preserving the Cartan matrix, or again the automorphisms of the absolute Dynkin diagram. The group $\mathrm{Aut}(\Delta)$ acts on $W$ by permuting the corresponding simple reflections. Each $\delta \in \mathrm{Aut}(\Delta)$ has a unique lift to an automorphism of $G_{\mathrm{ad}}$ preserving the chosen pinning. Denoting this lift by $\delta$ as well, it satisfies
\begin{equation*}
    \delta(x_{\alpha}(u)) = x_{\delta(\alpha)}(u),
\end{equation*}
for all simple roots $\alpha$ and $u \in k$. An automorphism of $G_{\mathrm{ad}}$ is said to be a \textit{pinned automorphism} if it is the lift of some $\delta \in \mathrm{Aut}(\Delta)$ as we just described.

Let $F_q$ be the Frobenius morphism of the split $\mathbb{F}_q$-structure on $G_{\mathrm{ad}}$ determined by the pinning. It satisfies $F_q(x_{\alpha}(u)) = x_{\alpha}(u^q)$ and it commutes with every pinned automorphism $\delta$. In particular, with $\delta = \phi$ we still write $\phi$ for its pinned automorphism of $G_{\mathrm{ad}}$, and we have
\begin{equation}\label{eq:frobenius-pinning}
    F = F_q \circ \phi = \phi \circ F_q.
\end{equation}
We introduce the group $\Omega_{F, c}$ consisting of the Frobenius equivariant diagram automorphisms fixing the Coxeter element $c$, namely
\begin{equation}\label{eq:omega-definition}
    \Omega_{F, c} = \{ \delta \in \mathrm{Aut}(\Delta) \mid \delta \phi = \phi \delta \text{ and } \delta(c) = c \}.
\end{equation}
For $\delta \in \Omega_{F, c}$, we have $\delta F = F \delta$ and in particular $\delta$ restricts to an automorphism of the finite group $G_{\mathrm{ad}}^F$. For $B' \in X$, one has
\begin{equation*}
    \mathrm{pos} \left( \delta(B'), F(\delta(B')) \right) = \delta \left( \mathrm{pos}(B', F(B')) \right) = \delta(c) = c.
\end{equation*}
Hence $\delta$ preserves $X$. As an automorphism of the ambient flag variety $\mathcal B(G) \simeq \mathcal B(G_{\mathrm{ad}})$, it also preserves its closure $\overline X$ and the boundary $D$.

We form the semi-direct product $G_{\mathrm{ad}}^F \rtimes \Omega_{F, c}$ using the action of $\Omega_{F, c}$ on $G_{\mathrm{ad}}^F$ afforded by the pinned lifts. Explicitly, multiplication is given by
\begin{equation*}
    (g, \delta) (h, \epsilon) = \left( g \delta(h), \delta \epsilon \right).
\end{equation*}
Then $G_{\mathrm{ad}}^F \rtimes \Omega_{F, c}$ acts on the flag variety $\mathcal B(G)$ via
\begin{equation*}
    (g, \delta) \cdot B' = g \delta(B') g^{-1}.
\end{equation*}
The action of $(g, \delta)$ commutes with $F$ and preserves the pair $(\overline X, D)$. Therefore $G_{\mathrm{ad}}^F \rtimes \Omega_{F, c}$ also acts on the $k_0$-models $(\overline X_0, D_0)$. For every field extension $K/k_0$, base change and restriction to the open subvariety $X_{0, K}$ give homomorphisms
\begin{equation}\label{eq:natural-actions}
    G_{\mathrm{ad}}^F \rtimes \Omega_{F, c} \longrightarrow \mathrm{Aut}_K(\overline X_{0, K}, D_{0, K}) \longrightarrow \mathrm{Aut}_K(X_{0, K}).
\end{equation}

\subsection{Main results}

Our first theorem determines the automorphism group of the Coxeter variety under a condition on $q$ and on the absolute Dynkin diagram of $G$.

\begin{theorem}\label{thm:main}
    Suppose that no edge of the absolute Dynkin diagram of $G$ has multiplicity $q$. For every field extension $K/k_0$ both homomorphisms in \eqref{eq:natural-actions} are isomorphisms. In particular
    \begin{equation*}
        G_{\mathrm{ad}}^F \rtimes \Omega_{F, c} \xrightarrow{\sim} \mathrm{Aut}_K(X_{0, K}).
    \end{equation*}
\end{theorem}

The hypothesis of Theorem \ref{thm:main} is automatic if $q > 3$. For $q = 2$ it excludes double edges and for $q = 3$ it excludes triple edges from the absolute Dynkin diagram. In particular, the theorem applies for every $q$ if the Dynkin diagram of $G$ contains only simple edges.

The following result holds without any restriction on $q$ nor on the absolute Dynkin diagram of $G$.

\begin{theorem}\label{thm:building-descent}
    For every field extension $K/k_0$, restriction and base change
    induce isomorphisms
    \begin{equation*}
        \mathrm{Aut}_K(\overline X_{0, K}, D_{0, K}) \xrightarrow{\sim} \mathrm{Aut}_K(X_{0, K}) \xleftarrow{\sim} \mathrm{Aut}_{k_0}(X_0).
    \end{equation*}
    Moreover, the homomorphism \eqref{eq:building-action} is injective, so that these automorphism groups are finite.
\end{theorem}

The injectivity of \eqref{eq:building-action} means that $\mathrm{Aut}_K(X_{0,K})$, which can be identified with $\mathrm{Aut}_k(\overline X, D)$ via
\begin{equation*}
    \mathrm{Aut}_K(X_{0,K}) \simeq \mathrm{Aut}_{k_0}(X_0) \simeq \mathrm{Aut}_{k}(X) \simeq \mathrm{Aut}_k(\overline X, D),
\end{equation*}
acts faithfully on the rational spherical building $\mathscr B(G, F)$. Since $\mathrm{Aut}(\mathscr B(G, F))$ is finite, all these automorphism groups are also finite. 

Finally, recall that a dominant endomorphism $a$ of an integral $K$-variety $V$ is \textit{generically separable} if the extension $K(V)/a^*K(V)$ is separable.

\begin{theorem}\label{thm:rigidity}
    Let $K/k_0$ be a field extension. Every dominant generically separable $K$-endomorphism of $X_{0, K}$ is an automorphism. The only $G^F$-equivariant $K$-automorphism of $X_{0, K}$ is the identity. Consequently, every dominant generically separable $G^F$-equivariant $K$-endomorphism of $X_{0, K}$ is the identity.
\end{theorem}

In Section \ref{sec:building-action} we prove Theorems \ref{thm:building-descent} and \ref{thm:rigidity}. To prove Theorem \ref{thm:main}, it is then enough to identify $G_{\mathrm{ad}}^F \rtimes \Omega_{F, c}$ with the image of \eqref{eq:building-action}. This is done in Sections \ref{sec:intersection-numbers} and \ref{sec:automorphism-group}.

\section{Automorphisms of \texorpdfstring{$X_G(c)$}{XGc} and the rational building}\label{sec:building-action}

We first show that every dominant generically separable endomorphism of $X$ extends to an automorphism of $(\overline X, D)$. In particular, each automorphism of $X$ permutes the irreducible components of $D$ and hence acts on $\mathscr B(G, F)$. We prove that this action is faithful and use it to establish the descent and equivariance assertions of Theorems \ref{thm:building-descent} and \ref{thm:rigidity}.

\subsection{Extension to the compactification}

If $V$ is an integral $K$-variety, we write $\mathrm{End}_K^{\mathrm{dom, sep}}(V)$ for the monoid of dominant generically separable $K$-morphisms $V \to V$. For a smooth $K$-variety $Y$ of pure dimension $n$, we write $\omega_Y \coloneq \bigwedge^n \Omega^1_{Y/K}$ for its canonical bundle. For a divisor $E$ on $Y$, we write $\omega_Y(E) = \omega_Y \otimes \mathcal{O}_Y(E)$ for the log canonical bundle of $(Y, E)$. The following Lemma is \cite{langer_birational_2019} Lemma 6.4 but stated over an arbitrary field.

\begin{lemma}\label{lem:log-extension}
    Let $K$ be a field, let $Y$ be a smooth projective geometrically integral $K$-variety and let $E$ be a reduced divisor with geometric simple normal crossings. Put $V = Y \setminus E$. If $\omega_Y(E)$ is ample, then every dominant generically separable $K$-morphism $u: V \to V$ extends uniquely to an automorphism of $(Y, E)$.
\end{lemma}

\begin{proof}
Let $\overline{K}$ be an algebraic closure of $K$. By \cite{langer_birational_2019} Lemma 6.4, the morphism $u_{\overline{K}}$ extends to an automorphism $\overline{u}$ of $Y_{\overline{K}}$. As $u_{\overline{K}}$ takes its values in $V_{\overline{K}}$, we have $\overline{u}^{-1}(E_{\overline{K}}) \subseteq E_{\overline{K}}$. In fact equality holds since both divisors are reduced and have the same number of irreducible components.

Let $\Gamma \subset Y \times_K Y$ be the scheme-theoretic closure of the graph of $u$. By \cite{stacks-project} Tag 081I, $\Gamma_{\overline{K}}$ is the graph of $\overline{u}$. The two projections $\Gamma \to Y$ become isomorphisms over $\overline{K}$, and are therefore isomorphisms over $K$ by \cite{stacks-project} Tag 02L4. By composition they define an automorphism of $Y$ extending $u$, and this extension preserves $E$ because it does after base change to $\overline{K}$. The uniqueness of such an extension follows because $V$ is dense in $Y$ and $Y$ is separated.
\end{proof}

\begin{proposition}\label{prop:log-ampleness}
    The line bundle $\omega_{\overline X_0}(D_0)$ is ample.
\end{proposition}

\begin{proof}
It is enough to prove ampleness after base change to $k$. If $G$ is a torus then $\overline X$ is a point and the assertion is immediate. Thus we may now assume that $r \geq 1$.

Let $G^{\mathrm{sc}} \to G_{\mathrm{ad}}$ be the simply connected covering. Let $B^{\mathrm{sc}}$ and $T^{\mathrm{sc}}$ be the Borel subgroup and maximal torus of $G^{\mathrm{sc}}$ mapping onto $B_{\mathrm{ad}}$ and $T_{\mathrm{ad}}$ respectively. The full flag varieties $\mathcal B(G) \simeq \mathcal B(G_{\mathrm{ad}}) \simeq \mathcal B(G^{\mathrm{sc}})$ can all be identified. Denote the lifted Frobenius morphism on $G^{\mathrm{sc}}$ by $F$ as well. For $\lambda \in X^*(T^{\mathrm{sc}})$, we extend $\lambda$ to $B^{\mathrm{sc}}$ trivially on its unipotent radical and we let
\begin{equation*}
    \mathcal{L}_{\lambda} \coloneq G^{\mathrm{sc}} \times^{B^{\mathrm{sc}}} k_{\lambda}
\end{equation*}
be the associated homogeneous line bundle on $G/B$, see \cite{demazure_desingularisation_1974} Paragraph 3.4 and \cite{gortz_deligne-lusztig_2026} Section 2.1 for instance. Here $k_{\lambda}$ is $k$ on which $B^{\mathrm{sc}}$ acts through $\lambda$. With the positive roots being determined by $B^{\mathrm{sc}}$, the line bundle $\mathcal{L}_{\lambda}$ is ample whenever $\lambda$ is strictly antidominant by \cite{hansen_geometry_1999} Theorem 1.3. 

Let $\rho \in X^*(T^{\mathrm{sc}})$ be the half-sum of the positive roots. Hansen's canonical bundle formula in \cite{hansen_canonical_1999} Proposition 1 gives
\begin{equation}
    \omega_{\overline X}(D) \simeq (\mathcal{L}_{\rho - F^*\rho})_{|\overline X} = (\mathcal{L}_{(1-q)\rho})_{|\overline X},
\end{equation}
where $F^* \rho = q\rho$ since $\phi$ permutes the positive roots. Since $q > 1$, $(1-q)\rho$ is strictly antidominant. Thus $\mathcal{L}_{(1-q)\rho}$ is ample on $G/B$, and its restriction to the closed subvariety $\overline X$ is ample as well.
\end{proof}

\begin{corollary}\label{cor:extension}
    For every field extension $K/k_0$, restriction induces an isomorphism
    \begin{equation*}
        \mathrm{Aut}_K(\overline X_{0, K}, D_{0, K}) \xrightarrow{\sim} \mathrm{Aut}_K(X_{0, K}) = \mathrm{End}^{\mathrm{dom, sep}}_K(X_{0, K}).
    \end{equation*}
\end{corollary}

\begin{proof}
By Proposition \ref{prop:log-ampleness}, the line bundle $\omega_{\overline X_0}(D_0)$ is ample and remains so after base change to $K$. The assertion therefore follows from Lemma \ref{lem:log-extension} applied with $Y = \overline X_{0, K}$ and $E = D_{0, K}$.
\end{proof}

\subsection{The one-dimensional strata}

Recall from Subsection \ref{subsec:compactification} that for a rational parabolic subgroup $P$ of type $I$, we have $C_P \simeq X_{L_P}(c_I)$ and $\dim C_P = |I/\phi|$. Thus $C_P$ is a curve if and only if $I$ consists of a single $\phi$-orbit. We can describe the pair $(\overline{C_P}, \overline{C_P} \setminus C_P)$ explicitly as follows.

\begin{lemma}\label{lem:rank-one-geometry}
    Let $P$ be a rational parabolic subgroup whose type $I$ consists of a single $\phi$-orbit and let $m \coloneq |I|$. The pair $(\overline{C_P}, \overline{C_P} \setminus C_P)$ has one of the following descriptions over $k$.
    \begin{enumerate}
        \item If the simple roots corresponding to $I$ are pairwise orthogonal, then
        \begin{equation*}
            (\overline{C_P}, \overline{C_P} \setminus C_P) \simeq (\mathbb{P}^1, \mathbb{P}^1(\mathbb{F}_{q^m})).
        \end{equation*}
        The curve $\overline{C_P}$ has genus zero and $|\overline{C_P} \setminus C_P| = q^m + 1$.
        \item Otherwise $m = 2e$ is even, the root system generated by these simple roots has type $A_2^e$ and
        \begin{equation*}
            (\overline{C_P}, \overline{C_P} \setminus C_P) \simeq (H_{q^e}, H_{q^e}(\mathbb{F}_{q^{2e}})),
        \end{equation*}
        where
        \begin{equation*}
            H_{q^e} \coloneq \{x_0^{q^e+1} + x_1^{q^e+1} + x_2^{q^e+1} = 0\} \subset \mathbb{P}^2.
        \end{equation*}
        The curve $\overline{C_P}$ has genus $q^e(q^e-1)/2$ and $|\overline{C_P} \setminus C_P| = q^{3e} + 1$.
    \end{enumerate}
\end{lemma}

In both cases, the points of $\overline{C_P} \setminus C_P$ are the strata $C_{B'}$ indexed by the rational Borel subgroups $B' \subseteq P$.

\begin{proof}
Let $s$ denote the unique $s_i$ belonging to $I$. By Subection \ref{subsec:compactification}, $\overline{C_P}$ is the compactification of the Coxeter curve $C_P \simeq X_{L_P}(s)$ for the Levi quotient $L_P = P/U_P$, and the boundary is $X_{L_P}(1) = \mathcal B(L_P)^F$. Taking inverse images under $P \to L_P$ identifies $\mathcal B(L_P)^F$ with the set of rational Borel subgroups of $G$ contained in $P$.

Recall the root system $\Phi_I \subseteq \Phi(G, T)$ generated by the simple roots corresponding to $I$. It is the absolute root system of the Levi quotient $L_P$. Its Dynkin diagram is the subdiagram of the Dynkin diagram of $G$ consisting only of the vertices in $I$ and the arrows between them. Forgetting the arrows and replacing each multiple edge by a single edge gives an undirected graph which is a finite forest. Since $\phi$ acts transitively on $I$, every vertex has the same degree which is then either zero or one. 

In the first case, $\Phi_I$ has type $A_1^m$. In the second case, the forest consists of $e = m/2$ disjoint edges permuted cyclically by $\phi$. Since each vertex has orbit of length $2e$, $\phi^e$ exchanges the two extremities of each edge. The corresponding edge in the Dynkin diagram of $\Phi_I$ must therefore be single, since the arrow on a multiple edge would distinguish its two extremities. Thus $\Phi_I$ has type $A_2^e$.

We write the adjoint group of $L_P$ as the product of its simple factors
\begin{equation}\label{eq:rank-one-levi}
    L_P^{\mathrm{ad}} = L_0 \times \cdots \times L_{a-1}.
\end{equation}
These factors correspond to the connected components of the Dynkin diagram of $\Phi_I$. Thus $a = m$ if $\Phi_I$ has type $A_1^m$ and $a = e$ if it has type $A_2^e$. Since $F$ permutes the factors cyclically, we may number them so that $F(L_i) = L_{i+1}$ with indices taken modulo $a$, and so that the simple root corresponding to $s$ belongs to the root system of $L_0$. In particular, $F^a$ restricts to a Frobenius morphism on $L_0$.

We identify the flag varieties of $L_P$ and of $L_P^{\mathrm{ad}}$. Under \eqref{eq:rank-one-levi}, a Borel subgroup of $L_P^{\mathrm{ad}}$ is given by a tuple $(B_0, \ldots, B_{a-1})$ where $B_i$ is a Borel subgroup of $L_i$. Such a tuple belongs to $\overline{C_P}$ if and only if
\begin{equation*}
    \forall 1 \leq i < a, \quad B_i = F(B_{i-1}) \quad \text{and} \quad \mathrm{pos}(B_0, F(B_{a-1})) \leq s.
\end{equation*}
The first set of equalities gives $B_i = F^i(B_0)$ so that the last condition becomes $\mathrm{pos}(B_0, F^a(B_0)) \leq s$. Thus, as in \cite{lusztigCoxeterOrbitsEigenspaces1976a} Paragraph 1.18, the mapping $(B_0, \ldots , B_{a-1}) \mapsto B_0$ gives an isomorphism
\begin{equation}\label{eq:rank-one-projection}
    \overline{C_P} \simeq \overline X_{L_P^{\mathrm{ad}}}(s) \xrightarrow{\sim} \overline X_{L_0}(s),
\end{equation}
with inverse $B_0 \mapsto (B_0, F(B_0), \ldots, F^{a-1}(B_0))$. Here $L_0$ is equipped with the $\mathbb F_{q^a}$-structure afforded by $F^a$. This isomorphism also identifies $C_P$ with $X_{L_0}(s)$ and its boundary with $X_{L_0}(1) = \mathcal B(L_0)^{F^a}$. It is equivariant for the action of $(L_P^{\mathrm{ad}})^F \xrightarrow{\sim} L_0^{F^a}$ on both sides. 

Suppose first that $\Phi_I$ has type $A_1^m$. Then $L_0$ has type $A_1$ and $F^m$ is a split Frobenius. We may therefore identify $\mathcal B(L_0)$ with $\mathbb P^1$ so that $F^m$ acts as the $q^m$-power Frobenius. Then $C_P \simeq X_{L_0}(s) \simeq \mathbb P^1_k \setminus \mathbb P^1(\mathbb F_{q^m})$ and $\overline{C_P} \simeq \mathbb P^1_k$.

Suppose now that $\Phi_I$ has type $A_2^e$. Then $L_0 \simeq \mathrm{PGL}_3$ and its flag variety parametrizes pairs $V_1 \subset V_2 \subset k^3$ where $\dim V_i = i$. Since $\phi^e$ exchanges the two simple roots of $L_0$, the restriction of $F^e$ to $L_0$ is a unitary Frobenius. By \cite{gortz_deligne-lusztig_2026} Lemma 7.1, $F^e$ sends $(V_1, V_2)$ to $(V_2^{\perp}, V_1^{\perp})$ with respect to some nondegenerate $\mathbb F_{q^{2e}}/\mathbb F_{q^e}$-Hermitian form. Choose an orthonormal basis for this form. We write $[x]$ for the homogeneous coordinates of the line $V_1$ and $[y]$ for the coefficients of a linear equation defining the plane $V_2$ in $k^3$. Then $V_1 \subset V_2$ means that $\sum_{i=0}^2 x_i y_i = 0$ and in these coordinates
\begin{equation*}
    F^e([x], [y]) = ([y^{(q^e)}], [x^{(q^e)}]),
\end{equation*}
where the superscript $(q^e)$ means raising each coefficient to the power $q^e$. 

If $s$ is the simple reflection that changes the line, then 
\begin{equation*}
    \mathrm{pos}((V_1, V_2), (V_2^{\perp}, V_1^{\perp})) \leq s \iff V_2 = V_1^{\perp}.
\end{equation*}
Thus $[y] = [x^{(q^e)}]$ and we get $\sum_{i=0}^2 x_i^{q^e+1} = 0$. The mapping $(V_1, V_2) \mapsto V_1$ identifies $\overline{C_P}$ with $H_{q^e}$. If $s$ changes the plane, the condition above becomes $V_1 = V_2^{\perp}$ so that $[x] = [y^{(q^e)}]$. In this case, the mapping $(V_1, V_2) \mapsto V_2$ also identifies $\overline{C_P}$ with $H_{q^e}$ within the dual projective plane.

In the first parametrization the pair $(V_1, V_2)$ is fixed by $F^e$ precisely when $[x^{(q^{2e})}] = [x]$, and in the second precisely when $[y^{(q^{2e})}] = [y]$. In either case the boundary therefore corresponds to $H_{q^e}(\mathbb F_{q^{2e}})$. The genus of $H_{q^e}$ is
$q^e(q^e - 1)/2$ and it has $q^{3e}+1$ points over $\mathbb F_{q^{2e}}$ by \cite{hansen_deligne-lusztig_1992} Proposition 3.2.
\end{proof}

\subsection{Faithfulness of the action on the building}

For a rational Borel subgroup $B'$, we have an isomorphism
\begin{equation}\label{eq:torus-quotient}
    X/U_{B'}^F \simeq \mathbb{G}_m^r,
\end{equation}
see \cite{lusztigCoxeterOrbitsEigenspaces1976a} Corollary 2.7. The quotient morphism $X \to X/U_{B'}^F$ is finite so in particular $X$ is affine.

\begin{lemma}\label{lem:generating-units}
    There exist finitely many units $u_1, \ldots, u_N \in \Gamma(X, \mathcal{O}_X)^{\times}$ such that
    \begin{equation*}
        k(X) = k(u_1, \ldots, u_N). 
    \end{equation*}
\end{lemma}

\begin{proof}
Let $B^-$ be the rational Borel subgroup opposite to $B$ with respect to $T$ and choose coordinates for the two split tori describing the quotients in \eqref{eq:torus-quotient} associated with $B$ and $B^-$. Their pullbacks to $X$ define units in $\Gamma(X, \mathcal{O}_X)^{\times}$ which generate the fields $k(X)^{U_B^F}$ and $k(X)^{U_{B^-}^F}$ respectively.

Let $\Gamma$ be the image of $G^F$ in $\mathrm{Aut}_k(k(X))$. The images of $U_B^F$ and of $U_{B^-}^F$ in $\Gamma$ intersect trivially. Indeed, suppose that $g \in U_B^F$ and $h \in U_{B^-}^F$ have the same image in $\Gamma$. Since an automorphism of $X$ is determined by its action on $k(X)$, $g$ and $h$ induce the same action on $X$ and therefore on $\overline X$ as well, since $X$ is dense. As $g$ fixes the point $C_B$, so does $h$. Thus $h$ normalizes $B$ so it belongs to $B$. Therefore $h \in U_{B^-} \cap B = 1$, and the common image of $g$ and $h$ in $\Gamma$ is then the identity.

The extension $k(X)/k(X)^{\Gamma}$ is finite Galois with group $\Gamma$. By Galois correspondence, the subgroup fixing the compositum $k(X)^{U_B^F}k(X)^{U_{B^-}^F}$ is the intersection of the images of $U_B^F$ and of $U_{B^-}^F$ in $\Gamma$. Hence $k(X)^{U_B^F}k(X)^{U_{B^-}^F} = k(X)$. The $2r$ units specified at the beginning of the proof thus generate $k(X)$.
\end{proof}

By Corollary \ref{cor:extension}, the group $\mathrm{Aut}_k(X)$ acts on $(\overline X, D)$ and hence on $\mathscr{B}(G,F)$ via \eqref{eq:building-action}.

\begin{proposition}\label{prop:faithful-action}
    The action of $\mathrm{Aut}_k(X)$ on $\mathscr{B}(G, F)$ is faithful.
\end{proposition}

\begin{proof}
If $r = 0$ then $\overline X$ is a point and there is nothing to prove. Thus we assume $r \geq 1$. By Corollary \ref{cor:extension}, it is enough to show that an automorphism $a \in \mathrm{Aut}_k(\overline X, D)$ fixing each irreducible component of $D$ is the identity.

Let $u \in \Gamma(X, \mathcal{O}_X)^{\times}$. Viewed as a rational function on $\overline X$, its divisor is supported on $D$. Since $a$ fixes every irreducible component of $D$, we have
\begin{equation*}
    \mathrm{div}_{\overline X}(a^*u) = a^*\mathrm{div}_{\overline X}(u) = \mathrm{div}_{\overline X}(u).
\end{equation*}
The rational function $a^*u/u$ consequently has zero divisor. Since $\overline X$ is normal, this implies that this function and its inverse are regular everywhere. And since $\overline X$ is projective, we deduce that it is a constant. Thus
\begin{equation*}
    \exists \lambda_u \in k^{\times}, \qquad a^*u = \lambda_u u.
\end{equation*}
We apply this to the units $u_1, \ldots, u_N$ of Lemma \ref{lem:generating-units}. Since $k = \overline{\mathbb F_p}$, there is an integer $n \geq 1$ which is prime to $p$ and such that $\lambda_{u_i}^n = 1$ for every $i$. It follows that $a^n$ acts trivially on $k(X) = k(u_1, \ldots, u_N)$ and hence is the identity on $\overline X$. In particular, $a$ has finite order prime to $p$.

By \eqref{eq:boundary-intersection} $a$ preserves each closed stratum $\overline{C_P}$. In particular, it fixes every point $C_{B'}$ indexed by a rational Borel subgroup. Let us consider a one-dimensional closed stratum $\overline{C_P}$ and let $g$ denote its genus. By \cite{hirschfeld_algebraic_2008} Lemma 11.12, a nontrivial automorphism of $\overline{C_P}$ fixes at most $2g+2$ points. However, the restriction $a_{|\overline{C_P}}$ fixes every point of $\overline{C_P} \setminus C_P$. In case (1) of Lemma \ref{lem:rank-one-geometry}, there are $q^m + 1 > 2 = 2g+2$ such points. In case (2), there are $q^{3e} + 1 > q^e(q^e - 1) + 2 = 2g+2$ such points. Thus $a_{|\overline{C_P}}$ is the identity. In particular, if $r = 1$ then we are done by taking $P = G$. 

Assume now that $r \geq 2$. There are exactly $r$ irreducible components $D_1, \ldots, D_r$ of $D$ passing through the point $C_B$. For each $i$, let $P_i$ denote the rational parabolic subgroup containing $B$ such that $\overline{C_{P_i}} = \bigcap_{j \neq i} D_j$. Then $\overline{C_{P_i}}$ is one-dimensional, and since $D$ has simple normal crossings we may choose a regular system of parameters $z_1, \ldots, z_r$ in $\mathcal{O}_{\overline X, C_B}$ such that $D_i$ has local equation $z_i = 0$. The tangent line $T_{C_B} \overline{C_{P_i}}$ is then defined
by the equations $dz_j = 0$ for all $j \neq i$, so
\begin{equation*}
    T_{C_B}\overline X = \bigoplus_{i = 1}^r T_{C_B}\overline{C_{P_i}}.
\end{equation*}
As $a_{|\overline{C_{P_i}}}$ is the identity for every $i$, the differential $da_{C_B}$ is the identity on $T_{C_B}\overline X$. Let us write $\mathfrak{m}_{C_B}$ for the maximal ideal of $\mathcal{O}_{\overline X, C_B}$. We consider
\begin{equation*}
    \forall 1 \leq i \leq r, \qquad z_i' \coloneq \frac{1}{n} \sum_{j = 0}^{n-1} (a^j)^*z_i.
\end{equation*}
Since $a^n = 1$, we have $a^*z_i' = z_i'$ for all $i$. Moreover, $da_{C_B} = 1$ implies that $z_i' \equiv z_i \pmod{\mathfrak{m}_{C_B}^2}$, so the $z_i'$ too form a regular system of parameters in $\mathcal{O}_{\overline X, C_B}$. Since $\overline X$ is smooth at $C_B$ we have
\begin{equation*}
    \widehat{\mathcal{O}}_{\overline X, C_B} \simeq k[[z_1', \ldots, z_r']].
\end{equation*}
By pullback, $a$ induces a continuous $k$-algebra automorphism of $\widehat{\mathcal{O}}_{\overline X, C_B}$ which fixes each $z_i'$. It is therefore the identity. Since $\mathcal{O}_{\overline X, C_B} \hookrightarrow \widehat{\mathcal{O}}_{\overline X, C_B}$, we deduce that pullback by $a$ acts trivially on $\mathcal{O}_{\overline X, C_B}$ and on its fraction field which is nothing but $k(X)$. Hence $a$ is the identity on $\overline X$.
\end{proof}

\begin{corollary}\label{cor:finite-automorphism-group}
    The group $\mathrm{Aut}_k(X)$ is finite.
\end{corollary}

\begin{proof}
By Proposition \ref{prop:faithful-action}, this group embeds in $\mathrm{Aut}(\mathscr{B}(G,F))$ which is finite.
\end{proof}

\subsection{Descent of automorphisms to \texorpdfstring{$k_0$}{k0}}

\begin{lemma}\label{lem:automorphism-base-change}
    Let $\kappa$ be a field, let $\overline{\kappa}$ be an algebraic closure and let $V$ be an affine $\kappa$-scheme of finite type. Suppose that $\mathrm{Aut}_{\overline{\kappa}}(V_{\overline{\kappa}})$ is finite and that all its elements are defined over $\kappa$. Then, for every field extension $K/\kappa$, base change induces an isomorphism
    \begin{equation*}
        \mathrm{Aut}_{\kappa}(V) \xrightarrow{\sim} \mathrm{Aut}_K(V_K).
    \end{equation*}
\end{lemma}

\begin{proof}
The fact that the map $\mathrm{Aut}_{\kappa}(V) \to \mathrm{Aut}_K(V_K)$ is injective follows from faithful flatness. Next, let us write $V = \mathrm{Spec}(R)$ for some finitely generated $\kappa$-algebra $R$. For each $\kappa$-algebra $S$, we write $R_S = R \otimes_{\kappa} S$. We fix generators $r_1, \ldots, r_s$ of $R$ as a $\kappa$-algebra as well as a basis $(e_j)_{j \in J}$ of $R$ as a $\kappa$-vector space. An $S$-algebra automorphism $u$ of $R_S$ is determined by its values on the generators $r_i \otimes 1$. For $1 \leq i \leq s$, write
\begin{equation*}
    u(r_i \otimes 1) = \sum_{j \in J} e_j \otimes c_{ij}(u),
\end{equation*}
for some uniquely determined coefficients $c_{ij}(u) \in S$, where each sum has only finitely many nonzero terms.

Let $a \in \mathrm{Aut}_K(R_K)$ and let $A \subseteq K$ be the $\kappa$-subalgebra generated by the coefficients $c_{ij}(a)$ and $c_{ij}(a^{-1})$. Thus $A$ is a finitely generated $\kappa$-domain. Since $a$ and $a^{-1}$ both send each $r_i \otimes 1$ into $R_A$, they restrict to mutually inverse $A$-algebra automorphisms of $R_A$.

Suppose towards a contradiction that $a$ differs from the base change of every $\gamma \in \mathrm{Aut}_{\kappa}(R)$. For each such $\gamma$, the two automorphisms differ on at least one of the generators, so we may choose indices $i, j$ such that
\begin{equation*}
    b_{\gamma} \coloneq c_{ij}(a) - c_{ij}(\gamma) \not = 0.
\end{equation*}
Since $c_{ij}(\gamma) \in \kappa$, we have $b_{\gamma} \in A$. Since $\mathrm{Aut}_\kappa(R)$ is finite, by \cite{lang_algebra_2002} Chapter IX Corollary 1.3 there is a $\kappa$-algebra homomorphism $\sigma: A \to \overline{\kappa}$ such that $\sigma(b_{\gamma}) \not = 0$ for all $\gamma \in \mathrm{Aut}_{\kappa}(R)$. Base changing the restriction of $a$ to $R_A$ along $\sigma$, we obtain an automorphism $a_{\sigma}$ of $R_A \otimes_{A, \sigma} \overline{\kappa} \simeq R_{\overline{\kappa}}$. By hypothesis, any such automorphism is defined over $\kappa$. Therefore $a_{\sigma}$ is the base change of some $\gamma_0 \in \mathrm{Aut}_{\kappa}(R)$. But then it follows that
\begin{equation*}
    \forall 1 \leq i \leq s, \forall j \in J, \qquad \sigma(c_{ij}(a)) = c_{ij}(a_{\sigma}) = c_{ij}(\gamma_0).
\end{equation*}
This implies that $\sigma(b_{\gamma_0}) = 0$ which is a contradiction. Hence $a$ is the base change of a $\kappa$-algebra automorphism of $R$, proving surjectivity.
\end{proof}

\begin{proof}[Proof of Theorem \ref{thm:building-descent}]
For each rational parabolic subgroup $P$ of type $I$, the description $C_P = \{B' \in X_G(c_I) \mid B' \subseteq P\}$ and the equality $\phi^d(c_I) = c_I$ show that $C_P$ and its closure are defined over $k_0$. In particular, every irreducible component of $D$ is defined over $k_0$.

Let $a\in\mathrm{Aut}_k(X)$ and $\tau \in \mathrm{Gal}(k/k_0)$. By Corollary \ref{cor:extension}, both $a$ and its Galois conjugate $\tau(a)$ extend uniquely to automorphisms of $(\overline X, D)$. Since $\tau$ fixes each $\overline{C_M}$, these extensions induce the same permutation of the irreducible components of $D$. By Proposition \ref{prop:faithful-action}, we deduce that $\tau(a) = a$. Therefore $a$ is defined over $k_0$ by Galois descent.

The variety $X$ is affine by \eqref{eq:torus-quotient} and hence $X_0$ is affine. Besides, the group $\mathrm{Aut}_k(X)$ is finite by Corollary \ref{cor:finite-automorphism-group}. By Lemma \ref{lem:automorphism-base-change}, we deduce that base change induces an isomorphism
\begin{equation*}
    \mathrm{Aut}_{k_0}(X_0) \xrightarrow{\sim} \mathrm{Aut}_K(X_{0, K})
\end{equation*}
for every extension $K/k_0$, and the action of $\mathrm{Aut}_K(X_{0, K})$ on $\mathscr{B}(G,F)$ is therefore faithful. Combining with Corollary \ref{cor:extension}, this proves Theorem \ref{thm:building-descent}.
\end{proof}

\subsection{\texorpdfstring{$G^F$}{GF}-equivariant automorphisms}

For a $K$-variety $V$ equipped with a $G^F$-action, we write $\mathrm{Aut}_{K, G^F}(V)$ for the subgroup of $K$-automorphisms of $V$ commuting with this action. 

\begin{lemma}\label{lem:building-centralizer}
    Let $H \subseteq G^F$ be a subgroup containing $U_{B'}^F$ for some rational Borel subgroup $B'$, and suppose that $H$ acts transitively on the rational Borel subgroups of $G$. Then the centralizer of $H$ in $\mathrm{Aut}(\mathscr{B}(G,F))$ is trivial.
\end{lemma}

\begin{proof}
If $G$ is a torus, the building is empty and there is nothing to prove. Otherwise, we have $r \geq 1$. Up to replacing $H$ with some conjugate, we can assume that $B = B'$. By the rational Bruhat decomposition, see \cite{digneRepresentationsFiniteGroups2020} Proposition 4.4.1(i) and (ii), we have
\begin{equation*}
    (G/B)^F = \bigsqcup_{w \in W^{\phi}} U^F_B w B/B,
\end{equation*}
where $W^{\phi} = \{w \in W \mid \phi(w) = w\}$. By the proof of \cite{digneRepresentationsFiniteGroups2020} Proposition 4.4.1(iii) we have $|U^F_B w B/B| = q^{\ell(w)}$. Thus, the summand for $w = 1$ is the only singleton. Identifying $(G/B)^F$ with the set of rational Borel subgroups of $G$, we deduce that $B$ is the unique rational Borel fixed by $U^F_B$ under conjugation.

Let $a \in\mathrm{Aut}(\mathscr{B}(G,F))$ commute with the action of $H$. Its permutation of maximal simplices induces a permutation of the rational Borel subgroups of $G$. Since $a(B)$ is fixed by $U^F_B$, we have $a(B) = B$. For every $h \in H$, it follows that
\begin{equation*}
    a(h B h^{-1}) = h a(B) h^{-1} = hBh^{-1}.
\end{equation*}
Since $H$ acts transitively on the rational Borel subgroups, we deduce that $a$ fixes all of them.

If $r = 1$, the maximal simplices are the vertices so we obtain $a = 1$. Otherwise we have $r \geq  2$. Let $v$ be a vertex and choose a maximal simplex $\sigma$ containing $v$. Every face of codimension one in the building lies in at least two maximal simplices, so there exists a maximal simplex $\sigma' \not = \sigma$ containing $\sigma \setminus \{v\}$. Thus $\sigma \setminus \sigma' = \{v\}$. Since $a$ fixes both $\sigma$ and $\sigma'$ as sets, it follows that $a(v) = v$. Hence $a$ fixes every vertex and is the identity.
\end{proof}

\begin{proof}[Proof of Theorem \ref{thm:rigidity}]
Let $K/k_0$ be a field extension and let $a \in \mathrm{Aut}_{K, G^F}(X_{0, K})$. By Theorem \ref{thm:building-descent}, $a$ induces an automorphism of $\mathscr{B}(G, F)$ commuting with $G^F$. Applying Lemma \ref{lem:building-centralizer} with $H = G^F$, we deduce that this automorphism of $\mathscr{B}(G,F)$ is trivial. By faithfulness, we conclude that $a = 1$. Eventually, Corollary \ref{cor:extension} states that $\mathrm{End}_K^{\mathrm{dom, sep}}(X_{0, K}) = \mathrm{Aut}_K(X_{0, K})$ and hence every dominant generically separable $G^F$-equivariant endomorphism of $X_{0, K}$ is the identity.
\end{proof}

\begin{corollary}\label{cor:equivariant-descent}
    Let $K/k_0$ be a field extension and let $Z$ be a $K$-variety equipped with an action of $G^F$. There is at most one $G^F$-equivariant $K$-isomorphism
    \begin{equation*}
        X_{0, K} \xrightarrow{\sim} Z.
    \end{equation*}
    If such an isomorphism exists over a separable closure $K^{\mathrm{sep}}$, then it descends uniquely to $K$.
\end{corollary}

\begin{proof}
Two such isomorphisms differ by a $G^F$-equivariant automorphism of $X_{0, K}$, so the uniqueness of such an isomorphism follows from Theorem \ref{thm:rigidity}. If $u: X_{0, K^{\mathrm{sep}}} \xrightarrow{\sim} Z_{K^{\mathrm{sep}}}$ is equivariant, so is each Galois conjugate $\tau(u)$. By unicity we have $\tau(u) = u$ for every $\tau \in \mathrm{Gal}(K^{\mathrm{sep}}/K)$, and therefore $u$ is defined over $K$ by Galois descent.
\end{proof}

\section{Intersection numbers and the Coxeter element}\label{sec:intersection-numbers}

In this section, we establish some auxiliary results that will lead to the proof of Theorem \ref{thm:main} in Section \ref{sec:automorphism-group}. For $w \in W$ we denote by $\mathrm{Supp}(w) \subseteq \Delta$ the support of $w$, that is the set of simple reflections occurring in some (equivalently, in any) reduced expression for $w$. In particular, we have
\begin{equation*}
    \mathrm{Supp}(c) = \{s_1, \ldots, s_r\}.
\end{equation*}
Two Coxeter elements with the same support can still differ depending on the order in which we multiply the simple reflections. Once the support of $c$ is fixed, we prove in Proposition \ref{prop:coxeter-order} that $(\overline X, D)$ and the parabolic types of its strata $C_P$ determine $c$ itself.  

Throughout, we write $\alpha_1, \ldots, \alpha_r$ for the simple roots corresponding to $s_1, \ldots , s_r$ respectively. We also sometimes write $s_{\alpha_i}$ instead of $s_i$.

\subsection{Degrees of homogeneous line bundles}

For $\alpha \in \{\alpha_1, \ldots, \alpha_r\}$, let $I_{\alpha} \subseteq \Delta$ be the $\phi$-orbit of $s_{\alpha}$ and let $m_{\alpha} \coloneq |I_{\alpha}|$ be its cardinality. By Subsection \ref{subsec:compactification}, $\overline{C_{P_{I_{\alpha}}}}$ is the compactification of the Coxeter curve for $s_{\alpha}$ in the standard Levi subgroup of type $I_{\alpha}$.

For $\lambda \in X^*(T^{\mathrm{sc}})$, recall the homogeneous line bundle $\mathcal{L}_{\lambda}$ on $G/B$ defined in the proof of Proposition \ref{prop:log-ampleness}. For a simple root $\beta$, the standard parabolic subgroup $P_{\{s_{\beta}\}}$ need not be rational. Nonetheless, by \cite{demazure_desingularisation_1974} Section 2 Lemme 2, upon identifying the curve $P_{\{s_{\beta}\}}/B \simeq \mathbb{P}^1$ with the projective line one has
\begin{equation}\label{eq:root-line-degree}
    (\mathcal{L}_{\lambda})_{|P_{\{s_{\beta}\}}/B} \simeq \mathcal{O}_{\mathbb{P}^1} \left(-\langle \lambda, \beta^{\vee} \rangle \right).
\end{equation}
The minus sign comes from applying the lemma with $\alpha = -\beta$ in the notations of \cite{demazure_desingularisation_1974}. 

The endomorphism induced by the Frobenius morphism $F$ on $X_*(T^{\mathrm{sc}})$ is $F_* = q\phi$ and it satisfies
\begin{equation*}
    \forall \lambda \in X^*(T^{\mathrm{sc}}), \forall v \in X_*(T^{\mathrm{sc}}), \qquad  \langle F^*\lambda, v \rangle = \langle \lambda, F_*v \rangle.
\end{equation*}
For $\alpha \in \{\alpha_1, \ldots, \alpha_r\}$ we define
\begin{equation}\label{eq:degree-cocharacter}
    \begin{split}
    t_{\alpha} & \coloneq \begin{cases}
        1, & \text{if $\Phi_{I_{\alpha}}$ has type $A_1^{m_{\alpha}}$},\\
        q^{m_{\alpha}/2}+1, & \text{if $\Phi_{I_{\alpha}}$ has type $A_2^{m_{\alpha}/2}$},
    \end{cases}\\
    \nu_{\alpha} & \coloneq t_{\alpha} \sum_{j = 0}^{m_{\alpha} - 1} q^j \phi^j(\alpha^{\vee}) \in X_*(T^{\mathrm{sc}}).
    \end{split}
\end{equation}

\begin{lemma}\label{lem:degree-functional}
    For every $\lambda \in X^*(T^{\mathrm{sc}})$, one has
    \begin{equation*}
        \deg \left( (\mathcal{L}_{\lambda})_{|\overline{C_{P_{I_{\alpha}}}}} \right) = -\langle \lambda, \nu_{\alpha} \rangle.
    \end{equation*}
    Moreover we have $F_* \nu_{\alpha} - \nu_{\alpha} = (q^{m_{\alpha}} - 1) t_{\alpha} \alpha^{\vee}$. 
\end{lemma}

\begin{proof}
Fix $\alpha \in \{\alpha_1, \ldots, \alpha_r\}$. By definition, $C_{P_{I_{\alpha}}}$ is contained in $P_{I_{\alpha}}/B$, which is the fiber of the projection $G/B \to G/P_{I_{\alpha}}$ over the identity coset. Since this fiber is closed in $G/B$, it also contains $\overline{C_{P_{I_{\alpha}}}}$.

Recall the decomposition \eqref{eq:rank-one-levi} of the adjoint group of the Levi quotient into its simple factors
\begin{equation*}
    L_{P_{I_{\alpha}}}^{\mathrm{ad}} = L_0 \times \cdots \times L_{a-1},
\end{equation*}
where the factors are numbered so that $\alpha$ is a simple root of $L_0$ and $F(L_j) = L_{j+1}$, with indices taken modulo $a$. We have $a = m_{\alpha}$ when $\Phi_{I_{\alpha}}$ has type $A_1^{m_{\alpha}}$ and $a = m_{\alpha}/2$ when it has type $A_2^{m_{\alpha}/2}$. For each $0 \leq j < a$, let $\pi_j$ denote the projection
\begin{equation*}
    \pi_j : P_{I_{\alpha}}/B \simeq \prod_{i = 0}^{a-1} \mathcal B(L_i) \longrightarrow \mathcal B(L_j).
\end{equation*}
By \eqref{eq:rank-one-projection}, the restriction
\begin{equation*}
    (\pi_0)_{|\overline{C_{P_{I_{\alpha}}}}} : \overline{C_{P_{I_{\alpha}}}} \xrightarrow{\sim} \overline X_{L_0}(s_{\alpha})
\end{equation*}
is an isomorphism, where $L_0$ is equipped with the $\mathbb F_{q^a}$-structure defined by $F^a$. Moreover,
\begin{equation*}
    \forall 0 \leq j < a, \qquad (\pi_j)_{|\overline{C_{P_{I_{\alpha}}}}} = F^j \circ (\pi_0)_{|\overline{C_{P_{I_{\alpha}}}}}.
\end{equation*}
The one-dimensional Schubert varieties in $P_{I_{\alpha}}/B$ are the curves $P_{\{s_{\gamma}\}}/B \simeq \mathbb P^1$ indexed by $s_{\gamma} \in I_{\alpha}$. By \cite{demazure_desingularisation_1974} Section 3 Proposition 1(a) and its corollary, a line bundle on $P_{I_{\alpha}}/B$ is determined up to isomorphism by its degrees on each of these curves.

Suppose first that $\Phi_{I_{\alpha}}$ has type $A_1^{m_{\alpha}}$. For each $0 \leq j < m_{\alpha}$, the unique simple root of $L_j$ is $\phi^j(\alpha)$ and the projection $\pi_j$ restricts to an isomorphism
\begin{equation*}
    P_{\{s_{\phi^j(\alpha)}\}}/B \xrightarrow{\sim} \mathcal B(L_j) \simeq \mathbb P^1.
\end{equation*}
Comparing degrees on these curves by \eqref{eq:root-line-degree}, we obtain
\begin{equation*}
    (\mathcal L_{\lambda})_{|P_{I_{\alpha}}/B} \simeq \bigotimes_{j = 0}^{m_{\alpha} - 1} \pi_j^* \mathcal O_{\mathbb P^1} \left(-\langle \lambda, \phi^j(\alpha^{\vee}) \rangle \right).
\end{equation*}
In this case $\overline X_{L_0}(s_{\alpha}) = \mathcal B(L_0)$. For each $0 \leq j < m_{\alpha}$, using compatible coordinates on $\mathcal B(L_0) \simeq \mathbb P^1$ and $\mathcal B(L_j) \simeq \mathbb P^1$, the map $F^j$ raises the coordinates to the power $q^j$. Taking pullback by $F^j$ therefore sends $\mathcal O_{\mathbb P^1}(n)$ to $\mathcal O_{\mathbb P^1}(q^j n)$ for all integers $n$. Thus, restricting the preceding tensor product to $\overline{C_{P_{I_{\alpha}}}}$ now gives
\begin{equation*}
    (\mathcal L_{\lambda})_{|\overline{C_{P_{I_{\alpha}}}}} \simeq \left( (\pi_0)_{|\overline{C_{P_{I_{\alpha}}}}} \right)^* \mathcal O_{\mathbb P^1} \left(-\sum_{j = 0}^{m_{\alpha} - 1} q^j \langle \lambda, \phi^j(\alpha^{\vee}) \rangle \right).
\end{equation*}
Since $(\pi_0)_{|\overline{C_{P_{I_{\alpha}}}}}$ is an isomorphism and $t_{\alpha} = 1$, taking degrees yields $\deg((\mathcal L_{\lambda})_{|\overline{C_{P_{I_{\alpha}}}}}) = -\langle \lambda, \nu_{\alpha} \rangle$ as desired.

Suppose now that $\Phi_{I_{\alpha}}$ has type $A_2^{m_{\alpha}/2}$ so that $m_{\alpha} = 2a$. For each $0 \leq j < a$, the two simple roots of $L_j$ are $\phi^j(\alpha)$ and $\phi^{a+j}(\alpha)$. We identify $\mathcal B(L_j)$ with the variety of flags consisting of a line $V_1$ in a plane $V_2$ in $k^3$, and we choose this identification so that $s_{\phi^j(\alpha)}$ changes the line and $s_{\phi^{a+j}(\alpha)}$ changes the plane. Composing $\pi_j$ with the two forgetful maps gives the morphisms
\begin{equation*}
    \begin{aligned}
        p_{\phi^j(\alpha)} : P_{I_{\alpha}}/B & \xrightarrow{\pi_j} \mathcal B(L_j) \xrightarrow{(V_1, V_2) \mapsto V_1} \mathbb P^2,\\
        p_{\phi^{a+j}(\alpha)} : P_{I_{\alpha}}/B & \xrightarrow{\pi_j} \mathcal B(L_j) \xrightarrow{(V_1, V_2) \mapsto V_2} (\mathbb P^2)^{\vee}.
    \end{aligned}
\end{equation*}
For $s_{\beta}, s_{\gamma} \in I_{\alpha}$ the restriction of $p_{\beta}$ to $P_{\{s_{\gamma}\}}/B$ is constant if $\beta \neq \gamma$ and is an isomorphism onto a projective line if $\beta = \gamma$. Hence
\begin{equation*}
    \deg\left( (p_{\beta}^* \mathcal O(-1))_{|P_{\{s_{\gamma}\}}/B} \right) = -\delta_{\beta, \gamma}.
\end{equation*}
For each simple root $\beta$ of $\Phi(G, T)$, let $\lambda_{\beta} \in X^*(T^{\mathrm{sc}})$ denote the corresponding fundamental weight characterized by the relation $\langle \lambda_{\beta}, \gamma^{\vee} \rangle = \delta_{\beta, \gamma}$ for every simple root $\gamma$. Thus, if $s_{\gamma} \in I_{\alpha}$ we have
\begin{equation*}
    \deg \left( (\mathcal L_{\lambda_{\beta}})_{|P_{\{s_{\gamma}\}}/B} \right) = -\langle \lambda_{\beta}, \gamma^{\vee} \rangle = -\delta_{\beta, \gamma},
\end{equation*}
by \eqref{eq:root-line-degree}. Comparing degrees, we obtain
\begin{equation*}
    (\mathcal L_{\lambda_{\beta}})_{|P_{I_{\alpha}}/B} \simeq p_{\beta}^*\mathcal O(-1)
\end{equation*}
for every $s_{\beta}\in I_{\alpha}$.

By the description obtained in the proof of Lemma \ref{lem:rank-one-geometry}, the projection $p_{\alpha}$ restricts to an isomorphism
\begin{equation*}
    (p_{\alpha})_{|\overline{C_{P_{I_{\alpha}}}}} : \overline{C_{P_{I_{\alpha}}}} \xrightarrow{\sim} H_{q^a}.
\end{equation*}
We use coordinates $[x_0:x_1:x_2]$ on $H_{q^a}$. For each $0 \leq j < a$ we may choose compatible coordinates on $\mathcal B(L_j)$ so that $F^j : \mathcal B(L_0) \to \mathcal B(L_j)$ amounts to raising them to the power $q^j$. We obtain
\begin{equation*}
    \begin{aligned}
        p_{\phi^j(\alpha)} : [x_0:x_1:x_2] & \longmapsto [x_0^{q^j}:x_1^{q^j}:x_2^{q^j}],\\
        p_{\phi^{a+j}(\alpha)} : [x_0:x_1:x_2] & \longmapsto [x_0^{q^{a+j}}:x_1^{q^{a+j}}:x_2^{q^{a+j}}].
    \end{aligned}
\end{equation*}
It follows that for each $0 \leq i < 2a$ we have
\begin{equation*}
    (\mathcal L_{\lambda_{\phi^i(\alpha)}})_{|\overline{C_{P_{I_{\alpha}}}}} \simeq \left( (p_{\alpha})_{|\overline{C_{P_{I_{\alpha}}}}} \right)^* \mathcal O_{H_{q^a}}(-q^i).
\end{equation*}
Since $H_{q^a}$ is a plane curve of degree $q^a+1$, this line bundle has degree $-q^i(q^a+1)$. For $i = 0$ and $i = a$, this recovers Hansen's computation in \cite{hansen_canonical_1999} Example 2 for the unitary Coxeter curve of type ${}^2A_2$ with $q^a$ in place of his $q$.

For an arbitrary $\lambda \in X^*(T^{\mathrm{sc}})$, the coefficient of the fundamental weight $\lambda_{\beta}$ in $\lambda$ is $\langle \lambda, \beta^{\vee} \rangle$. Since we have $\mathcal L_{\lambda + \mu} \simeq \mathcal L_{\lambda} \otimes \mathcal L_{\mu}$, we obtain
\begin{equation*}
    \deg\left((\mathcal L_{\lambda})_{|\overline{C_{P_{I_{\alpha}}}}}\right) = -(q^a + 1) \sum_{i = 0}^{m_{\alpha} - 1} q^i \langle \lambda, \phi^i(\alpha^{\vee}) \rangle = -\langle \lambda, \nu_{\alpha} \rangle,
\end{equation*}
where the last equality uses $t_{\alpha} = q^a + 1$, as desired.

Finally, in both cases we have $F_* = q\phi$ and $\phi^{m_{\alpha}}(\alpha^{\vee}) = \alpha^{\vee}$. Hence 
\begin{equation*}
    \begin{aligned}
        F_*\nu_{\alpha} - \nu_{\alpha} & = t_{\alpha} \left( \sum_{j = 1}^{m_{\alpha}} q^j \phi^j(\alpha^{\vee}) - \sum_{j = 0}^{m_{\alpha} - 1} q^j \phi^j(\alpha^{\vee}) \right) \\
        & = t_{\alpha} \left( q^{m_{\alpha}} \phi^{m_{\alpha}}(\alpha^{\vee}) - \alpha^{\vee} \right)\\
        & = (q^{m_{\alpha}} - 1) t_{\alpha} \alpha^{\vee}.
    \end{aligned}
\end{equation*}
\end{proof}

\subsection{Self-intersection numbers in rank two}

In this subsection we assume that $r \geq 2$ and we consider $\alpha, \beta \in \{\alpha_1, \ldots, \alpha_r\}$ with $\alpha \not = \beta$. We write $L \subseteq G$ for the rational Levi subgroup of type $I_{\alpha} \cup I_{\beta}$ containing $T$. Under the embedding $\mathcal B(L) \simeq L/(L \cap B) \subseteq G/B$, the Coxeter surfaces $\overline X_L(s_{\alpha} s_{\beta})$ and $\overline X_L(s_{\beta} s_{\alpha})$ contain the same curve $\overline{C_{P_{I_{\alpha}}}}$.

\begin{proposition}\label{prop:normal-degrees}
    One has
    \begin{align*}
        \deg N_{\overline{C_{P_{I_{\alpha}}}} / \overline X_L(s_{\alpha} s_{\beta})} & = \langle \beta, F_*\nu_{\alpha} \rangle,\\
        \deg N_{\overline{C_{P_{I_{\alpha}}}} / \overline X_L(s_{\beta} s_{\alpha})} & = \langle \beta, \nu_{\alpha} \rangle.
    \end{align*}
    These degrees are distinct if and only if $\alpha$ and $\beta$ are adjacent in the absolute Dynkin diagram of $G$.
\end{proposition}

\begin{proof}
The projection $\mathcal{B}(L) \to L/(L \cap P_{\{s_{\beta}\}})$ has fibers $(L \cap P_{\{s_{\beta}\}})/(L \cap B) \simeq \mathbb{P}^1$ and is a $\mathbb{P}^1$-bundle. The fiber product
\begin{equation*}
    Z_{\beta} \coloneq \mathcal{B}(L) \times_{L/(L \cap P_{\{s_{\beta}\}})} \mathcal{B}(L)
\end{equation*}
parametrizes pairs of Borel subgroups in $L$ whose relative position is at most $s_{\beta}$. Its diagonal $\Delta_{\beta} \subset Z_{\beta}$ is an effective Cartier divisor. We claim that its normal bundle is given by
\begin{equation*}
    N_{\Delta_{\beta} / Z_{\beta}} \simeq (\mathcal{L}_{-\beta})_{|\mathcal{B}(L)}.
\end{equation*}
In the right-hand side, we identify $\Delta_{\beta}$ with $\mathcal{B}(L)$ by the first projection. Indeed, applying the formula for the relative tangent bundle in \cite{jong_families_2011}, just after Lemma 14.4, to the group $L$ and its parabolic subgroup $L \cap P_{\{s_{\beta}\}}$, we have
\begin{equation*}
    N_{\Delta_{\beta} / Z_{\beta}} \simeq L \times^{L \cap B} \frac{\mathrm{Lie}(L \cap P_{\{s_{\beta}\}})}{\mathrm{Lie}(L \cap B)},
\end{equation*}
where $L \cap B$ acts on the quotient by the adjoint action. The only negative root of $L \cap P_{\{s_{\beta}\}}$ is $-\beta$. Thus, as a $T$-module, this quotient is just the root space $\mathrm{Lie}(U_{-\beta})$ of weight $-\beta$ as in \cite{jong_families_2011} p.72. Since this quotient is one dimensional, the unipotent radical of $L \cap B$ acts trivially. Therefore, it can be identified with $k_{-\beta}$ as an $(L \cap B)$-module. Thus $N_{\Delta_{\beta} / Z_{\beta}} \simeq L \times^{L \cap B} k_{-\beta} = (\mathcal{L}_{-\beta})_{|\mathcal{B}(L)}$ as claimed.

Now, by \eqref{eq:compactification} a point of $\overline X_L(s_{\alpha} s_{\beta})$ is a triple $(B_0, B_1, B_2)$ of Borel subgroups of $L$ with 
\begin{equation*}
    \mathrm{pos}(B_0, B_1) \leq s_{\alpha}, \qquad \mathrm{pos}(B_1, B_2) \leq s_{\beta}, \qquad B_2 = F(B_0).
\end{equation*}
Thus the mapping $(B_0, B_1, B_2) \mapsto (B_1, B_2)$ defines a morphism $p_{12} : \overline X_L(s_{\alpha}s_{\beta}) \to Z_{\beta}$. Likewise, a point of $\overline X_L(s_{\beta}s_{\alpha})$ is a triple as above with the roles of $s_{\alpha}$ and $s_{\beta}$ reversed. Thus the mapping $(B_0, B_1, B_2) \mapsto (B_0, B_1)$ defines a morphism $p_{01} : \overline X_L(s_{\beta}s_{\alpha}) \to Z_{\beta}$. Let
\begin{equation*}
    E_{12} \coloneq p_{12}^{-1}(\Delta_{\beta}) \subset \overline X_L(s_{\alpha}s_{\beta}), \qquad E_{01} \coloneq p_{01}^{-1}(\Delta_{\beta}) \subset \overline X_L(s_{\beta}s_{\alpha}),
\end{equation*}
be the scheme-theoretic inverse images of the diagonal. Thus $E_{12}$ is defined by $B_1 = B_2$ and $E_{01}$ by $B_0 = B_1$. The mapping $(B_0, B_1, B_2) \mapsto B_0$ thus identifies $E_{12}$ and $E_{01}$ with $\overline X_L(s_{\alpha})$. In particular $E_{12}$ (resp. $E_{01}$) is a smooth Cartier divisor in $\overline X_L(s_{\alpha}s_{\beta})$ (resp. in $\overline X_L(s_{\beta}s_{\alpha})$). The inverse isomorphisms are given by
\begin{equation*}
    \begin{aligned}
        \overline X_L(s_{\alpha}) & \xrightarrow{\sim} E_{12}, & B_0 & \longmapsto (B_0, F(B_0), F(B_0)),\\
        \overline X_L(s_{\alpha}) & \xrightarrow{\sim} E_{01}, & B_0 & \longmapsto (B_0, B_0, F(B_0)).
    \end{aligned}
\end{equation*}
Under the identification $\Delta_{\beta} \simeq \mathcal B(L)$, the restriction of $p_{12}$ to $E_{12}$ is therefore given by $B_0 \mapsto F(B_0)$, and that of $p_{01}$ to $E_{01}$ by $B_0 \mapsto B_0$. The curve $\overline{C_{P_{I_{\alpha}}}}$ is an irreducible component of $\overline X_L(s_{\alpha})$, and thus also of both $E_{12}$ and $E_{01}$ via the isomorphisms described above. Therefore, the restriction of $\mathcal{O}_{\overline X_L(s_{\alpha}s_{\beta})}(E_{12})$ and $\mathcal{O}_{\overline X_L(s_{\beta}s_{\alpha})}(E_{01})$ to $\overline{C_{P_{I_{\alpha}}}}$ is isomorphic to its normal bundle in $\overline X_L(s_{\alpha}s_{\beta})$ and $\overline X_L(s_{\beta}s_{\alpha})$ respectively.

Since $E_{12} = p_{12}^*\Delta_{\beta}$ and $E_{01} = p_{01}^*\Delta_{\beta}$ as Cartier divisors, it remains to pull back $\mathcal{O}_{Z_{\beta}}(\Delta_{\beta})|_{\Delta_{\beta}}
\simeq \mathcal{L}_{-\beta}|_{\mathcal{B}(L)}$ along the two maps described above. For $E_{12}$ this map sends $B_0$ to $F(B_0)$ and for $E_{01}$ it sends $B_0$ to $B_0$. We thus obtain
\begin{align*}
    N_{\overline{C_{P_{I_{\alpha}}}} / \overline X_L(s_{\alpha}s_{\beta})} & \simeq (F^*\mathcal{L}_{-\beta})_{|\overline{C_{P_{I_{\alpha}}}}} \simeq (\mathcal{L}_{-F^*\beta})_{|\overline{C_{P_{I_{\alpha}}}}},\\
    N_{\overline{C_{P_{I_{\alpha}}}} / \overline X_L(s_{\beta}s_{\alpha})} & \simeq (\mathcal{L}_{-\beta})_{|\overline{C_{P_{I_{\alpha}}}}}.
\end{align*}
By taking degrees and by Lemma \ref{lem:degree-functional} we deduce that
\begin{equation*}
    \begin{aligned}
        \deg N_{\overline{C_{P_{I_{\alpha}}}} / \overline X_L(s_{\alpha}s_{\beta})} & = \langle F^*\beta, \nu_{\alpha} \rangle = \langle \beta, F_*\nu_{\alpha} \rangle,\\
        \deg N_{\overline{C_{P_{I_{\alpha}}}} / \overline X_L(s_{\beta}s_{\alpha})} & = \langle \beta, \nu_{\alpha} \rangle.
    \end{aligned}
\end{equation*}
Subtracting the second degree from the first, we obtain $\langle \beta, F_*\nu_{\alpha} - \nu_{\alpha} \rangle = (q^{m_{\alpha}} - 1) t_{\alpha} \langle \beta, \alpha^{\vee} \rangle$. Since $(q^{m_{\alpha}} - 1) t_{\alpha} > 0$, the difference is nonzero if and only if $\langle \beta, \alpha^{\vee} \rangle \not = 0$, or equivalently if and only if $\alpha$ and $\beta$ are adjacent in the Dynkin diagram.
\end{proof}

\subsection{The relative order of non commuting simple reflections}

In this subsection, we consider another connected reductive group $G'$ over $k$ together with a Frobenius morphism $F'$ defining an $\mathbb F_q$-structure. We fix a rational maximal torus $T'$ contained in a rational Borel subgroup $B'$, as well as a Coxeter element $c' = s_{\alpha'_1} \cdots s_{\alpha'_{r'}}$ for $(G', F')$. We write $X' = X_{G'}(c')$ for the associated Coxeter variety, $\overline{X'}$ for its smooth compactification, and $D' = \overline{X'} \setminus X'$ for the boundary. If $P'$ is a rational parabolic subgroup of $G'$, we write $C_{P'}' \subset \overline{X'}$ for the associated stratum. Eventually, we write $(W', \Delta')$ for the associated Coxeter system and $\phi'$ for the induced action of $F'$ on $W'$ preserving $\Delta'$. We assume that there is an isomorphism $\delta : \Delta \xrightarrow{\sim} \Delta'$ between the based root data of $G_{\mathrm{ad}}$ and of $G'_{\mathrm{ad}}$ which is compatible with the Frobenius, namely such that $\delta \circ \phi = \phi' \circ \delta$. In particular, $r' = r$. We also write $\delta$ for the induced isomorphism $W \xrightarrow{\sim} W'$. Lastly, we assume that $\mathrm{Supp}(\delta(c)) = \mathrm{Supp}(c')$.

\begin{proposition}\label{prop:coxeter-order}
    Suppose that there is an isomorphism
    \begin{equation*}
        a : (\overline X, D) \xrightarrow{\sim} (\overline{X'}, D')
    \end{equation*}
    such that, for every proper rational parabolic subgroup $P \subset G$ of type $I$, there is a proper rational parabolic subgroup $P' \subset G'$ of type $\delta(I)$ satisfying
    \begin{equation*}
        a(\overline{C_P}) = \overline{C'_{P'}}.
    \end{equation*}
    Then $\delta(c) = c'$.
\end{proposition}

\begin{proof}
When $r \leq 1$, the conclusion already follows from the assumption that $\delta(c)$ and $c'$ have the same support. Thus we can assume that $r \geq 2$. By applying the hypothesis with $P = B$, we see that $a(C_B)$ is a point indexed by some rational Borel subgroup of $G'$. Since $G'^{F'}$ acts transitively on these subgroups, we may compose $a$ with an element of $G'^{F'}$ and assume that $a(C_B) = C_{B'}$.

Let $I \subsetneq \Delta$ be a $\phi$-stable subset. By hypothesis, $a(\overline{C_{P_I}}) = \overline{C'_{P'}}$ for some rational parabolic $P'$ of type $\delta(I)$. Since $C_{B'} \subset \overline{C'_{P'}}$, we actually have $B' \subset P'$. Thus $P' = P'_{\delta(I)}$ is the standard parabolic subgroup of $G'$ of type $\delta(I)$. In other words, for every $\phi$-stable subset $I \subsetneq \Delta$, we have
\begin{equation*}
    a(\overline{C_{P_I}}) = \overline{C'_{P'_{\delta(I)}}}.
\end{equation*}
This equality also holds for $I = \Delta$ since both sides are equal to $\overline{X'}$.

Let $\alpha, \beta \in \{\alpha_1, \ldots, \alpha_r\}$ be adjacent in the absolute Dynkin diagram, so that the simple reflections $s_{\alpha}$ and $s_{\beta}$ do not commute. Up to exchanging $\alpha$ and $\beta$, we can assume that $s_{\alpha}$ precedes $s_{\beta}$ in the reduced expression $c = s_{\alpha_1} \cdots s_{\alpha_r}$. By the equalities just proved above, we have $a(\overline{C_{P_{I_{\alpha} \cup I_{\beta}}}}) = \overline{C'_{P'_{\delta(I_{\alpha} \cup I_{\beta})}}}$ and $a(\overline{C_{P_{I_{\alpha}}}}) = \overline{C'_{P'_{\delta(I_{\alpha})}}}$. The isomorphism $a_{|\overline{C_{P_{I_{\alpha} \cup I_{\beta}}}}}$ therefore identifies the normal bundles, so in particular we have
\begin{equation*}
    \deg N_{\overline{C_{P_{I_{\alpha}}}} / \overline{C_{P_{I_{\alpha} \cup I_{\beta}}}}} = \deg N_{\overline{C'_{P'_{\delta(I_{\alpha})}}} / \overline{C'_{P'_{\delta(I_{\alpha} \cup I_{\beta})}}}}.
\end{equation*}
Since $\delta$ is compatible with the Frobenius morphisms, from the definition \eqref{eq:degree-cocharacter} we have
\begin{equation*}
    \nu'_{\delta(\alpha)} = \delta(\nu_{\alpha}).
\end{equation*}
Suppose now that $s_{\delta(\beta)}$ precedes $s_{\delta(\alpha)}$ in the reduced expression $c' = s_{\alpha'_1} \cdots s_{\alpha'_r}$. Thus, if $L$ (resp. $L'$) denotes the standard rational Levi subgroup of type $I_{\alpha} \cup I_{\beta}$ (resp. $\delta(I_{\alpha} \cup I_{\beta})$), then we have isomorphisms
\begin{equation*}
    \overline{C_{P_{I_{\alpha} \cup I_{\beta}}}} \simeq \overline X_L(s_{\alpha}s_{\beta}), \qquad \overline{C'_{P'_{\delta(I_{\alpha} \cup I_{\beta})}}} \simeq \overline X_{L'}(s_{\delta(\beta)}s_{\delta(\alpha)}).
\end{equation*}
By Proposition \ref{prop:normal-degrees}, we deduce that 
\begin{equation*}
    \langle \beta, F_*\nu_{\alpha} \rangle = \langle \delta(\beta), \nu'_{\delta(\alpha)} \rangle = \langle \beta, \nu_{\alpha} \rangle,
\end{equation*}
where the last equality follows from $\delta$ being an isomorphism of based root data. This is a contradiction since $\alpha$ and $\beta$ are adjacent in the absolute Dynkin diagram of $G$. It follows that $s_{\delta(\alpha)}$ precedes $s_{\delta(\beta)}$ in the reduced expression for $c'$. We can conclude that $\delta(c) = c'$ by \cite{shi_enumeration_1997} Proposition 1.3. 
\end{proof}

\section{The automorphism group of \texorpdfstring{$X_G(c)$}{XG(c)}}\label{sec:automorphism-group}

In this section, we complete the proof of Theorem \ref{thm:main} by computing $\mathrm{Aut}_k(X) \simeq \mathrm{Aut}_k(\overline X, D)$.

\subsection{The rank-one case}

We begin with the case $r = 1$.

\begin{lemma}\label{lem:rank-one-automorphisms}
    For any power $q$ of $p$, the natural actions induce isomorphisms
    \begin{equation*}
        \begin{aligned}
            \mathrm{PGL}_2(\mathbb{F}_q) & \xrightarrow{\sim} \mathrm{Aut}_k(\mathbb{P}^1, \mathbb{P}^1(\mathbb{F}_q)),\\
            \mathrm{PGU}_3(\mathbb F_q) & \xrightarrow{\sim} \mathrm{Aut}_k(H_q,H_q(\mathbb{F}_{q^2})).
        \end{aligned}
    \end{equation*}
\end{lemma}

\begin{proof}
Let $u$ be an automorphism of $\mathbb{P}^1$ preserving $\mathbb{P}^1(\mathbb{F}_q)$. Using affine coordinates, the images by $u$ of $0, 1$ and $\infty$ are three distinct rational points. We can compose $u$ with a suitable element of $\mathrm{PGL}_2(\mathbb{F}_q)$ so that it fixes $0, 1$ and $\infty$. Any such automorphism is the identity, which proves the first statement. 

Next, suppose first that $q > 2$. By \cite{hirschfeld_algebraic_2008} Theorem 12.24(iv), the natural action identifies $\mathrm{PGU}_3(\mathbb F_q)$ with $\mathrm{Aut}_k(H_q)$. These transformations are defined over $\mathbb{F}_{q^2}$ and therefore preserve $H_q(\mathbb{F}_{q^2})$. Consequently,
\begin{equation*}
    \mathrm{Aut}_k(H_q, H_q(\mathbb{F}_{q^2})) = \mathrm{Aut}_k(H_q) = \mathrm{PGU}_3(\mathbb F_q).
\end{equation*}

It remains to treat the case $q = 2$. To alleviate the notations we write $A \coloneq \mathrm{Aut}_k(H_2, H_2(\mathbb F_4))$. We fix some point $P \in H_2(\mathbb{F}_2)$. The smooth curve $H_2$ has genus one, thus taking $P$ as its origin makes it an elliptic curve over $\mathbb F_2$. The subgroup $A_P \subset A$ of automorphisms fixing $P$ has order at most $24$ by \cite{hirschfeld_algebraic_2008} Theorem 11.94(ii). Since $A$ permutes the nine points of $H_2(\mathbb{F}_4)$, it is finite and we have
\begin{equation*}
    |A| = |A\cdot P| \cdot |A_P| \leq 9 \times 24 = 216.
\end{equation*}
The natural action gives an embedding $\mathrm{PGU}_3(\mathbb F_2) \hookrightarrow A$ and
\begin{equation*}
    |\mathrm{PGU}_3(\mathbb F_2)| = 2^3(2^3 + 1)(2^2 - 1) = 216,
\end{equation*}
see \cite{hirschfeld_algebraic_2008} Example A.9(1) and (3). The assertion follows by cardinality.
\end{proof}

\begin{remark}
    For $q = 2$, the group $\mathrm{Aut}_k(H_2)$ is infinite since $H_2$ is an elliptic curve, up to fixing an origin. Indeed, translations by the points of $H_2(k)$ give infinitely many distinct automorphisms. 
\end{remark}

\begin{corollary}\label{cor:rank-one}
    Suppose that $r = 1$. Then $\Omega_{F, c} = 1$ and both homomorphisms in \eqref{eq:natural-actions} are isomorphisms for every field extension $K/k_0$.
\end{corollary}

\begin{proof}
Let us write $c = s_{\alpha}$. Every element of $\Omega_{F, c}$ fixes $s_{\alpha}$ and commutes with $\phi$, hence fixes $I_{\alpha}$ pointwise. Since $r = 1$ we have $I_{\alpha} = \Delta$ and therefore $\Omega_{F, c} = 1$.

By Theorem \ref{thm:building-descent}, it is enough to identify the action of $G_{\mathrm{ad}}^F$ on $(\overline X, D)$ with one of the two actions in Lemma \ref{lem:rank-one-automorphisms}. To this end, we apply Lemma \ref{lem:rank-one-geometry} with $P = G$. In the notation of \eqref{eq:rank-one-levi}, by projecting to $L_0$ we get two isomorphisms
\begin{equation*}
    G_{\mathrm{ad}}^F \xrightarrow{\sim} L_0^{F^a}, \qquad \overline X \xrightarrow{\sim} \overline X_{L_0}(s_{\alpha}).
\end{equation*}
The second is the isomorphism \eqref{eq:rank-one-projection} and is equivariant with respect to the first. The action of $G_{\mathrm{ad}}^F$ then becomes the natural action of $\mathrm{PGL}_2(\mathbb{F}_{q^a})$ on $(\mathbb{P}^1, \mathbb{P}^1(\mathbb{F}_{q^a}))$, or of $\mathrm{PGU}_3(\mathbb F_{q^a})$ on $(H_{q^a}, H_{q^a}(\mathbb{F}_{q^{2a}}))$.
\end{proof}

\subsection{Isomorphisms of rational buildings}\label{subsec:building-isomorphisms}

Recall from Subsection \ref{subsec:natural-actions} that we fixed an $F$-stable pinning of $G_{\mathrm{ad}}$ extending the pair $(B_{\mathrm{ad}}, T_{\mathrm{ad}})$. We denoted by $F_q$ the Frobenius morphism of the split $\mathbb F_q$-structure determined by this pinning, so that we have $F = F_q \circ \phi$ by \eqref{eq:frobenius-pinning}, where $\phi$ denotes the pinned lift of the action of $F$ on the absolute Dynkin diagram.

The same pinning determines a split $\mathbb F_p$-structure on $G_{\mathrm{ad}}$, as explained for instance in \cite{gortz_deligne-lusztig_2026} Section 1.2, just after Theorem 1.1. Let $F_p : G_{\mathrm{ad}} \to G_{\mathrm{ad}}$ denote its Frobenius morphism. Its restriction to $T_{\mathrm{ad}}$ is $t \mapsto t^p$ and we have
\begin{equation*}
    F_p(x_{\alpha}(u)) = x_{\alpha}(u^p),
\end{equation*}
for every simple root $\alpha$ and every $u \in k$. Since $q = p^f$, we have $F_p^f = F_q$. Moreover $F_p$ commutes with every pinned automorphism of $G_{\mathrm{ad}}$, so in particular with $\phi$ and hence also with $F$. We identify the parabolic subgroups of $G$ with those of $G_{\mathrm{ad}}$ via the quotient map. Since $F_p$ and $\phi$ both commute with $F$, the maps $P \mapsto F_p(P)$ and $P \mapsto \phi(P)$ permute the rational parabolic subgroups. We write $\mathrm{Fr}_p$ for the automorphism of $\mathscr B(G, F)$ induced by $F_p$, and we also write $\phi$ for the automorphism induced by $\phi$. We obtain
\begin{equation}\label{eq:field-diagram-action}
    \mathrm{Fr}_p^f = \phi^{-1}, \qquad \mathrm{Fr}_p^{fd} = 1, \qquad \text{in }\mathrm{Aut}(\mathscr{B}(G, F)).
\end{equation}

We also recall a theorem of Tits on isomorphisms of rational buildings. For $i = 1, 2$ let $G_i$ be an absolutely simple adjoint group over $k$ equipped with a Frobenius morphism $F_i$ defining an $\mathbb F_{q_i}$-structure, where $q_i$ is a power of $p$. We write $\mathbf G_i$ for the corresponding group over $\mathbb F_{q_i}$ so that $\mathbf G_i \otimes_{\mathbb F_{q_i}} k \simeq G_i$. We assume that both groups have relative semisimple rank at least two and we let
\begin{equation*}
    a : \mathscr B(G_1, F_1) \xrightarrow{\sim} \mathscr B(G_2, F_2)
\end{equation*}
be a simplicial isomorphism. By \cite{tits_buildings_1974} Corollary 3.26, $a$ is an isomorphism of buildings. Thus we can apply \cite{tits_buildings_1974} Theorem 5.8 which gives a field isomorphism $\tau : \mathbb F_{q_1} \xrightarrow{\sim} \mathbb F_{q_2}$ and a special $\mathbb F_{q_2}$-isogeny (in the sense of \cite{tits_buildings_1974} Paragraph 5.7.3)
\begin{equation*}
    u : {}^{\tau}\mathbf G_1 \longrightarrow \mathbf G_2, \qquad {}^{\tau}\mathbf G_1 \coloneq \mathbf G_1 \otimes_{\mathbb F_{q_1}, \tau} \mathbb F_{q_2},
\end{equation*}
such that $a(P) = u({}^{\tau} P)$ for every proper $\mathbb F_{q_1}$-parabolic subgroup $P$ of $\mathbf G_1$. In particular $q_1 = q_2$. Moreover, by the last assertion of the theorem and \cite{tits_buildings_1974} Paragraph 5.7.3, if $u$ is not an isomorphism, then necessarily $\mathbf G_1$ and $\mathbf G_2$ are split and the absolute Dynkin diagrams of $G_1$ and $G_2$ have an edge of multiplicity $p$. In particular, this implies that $p = 2$ or $3$.

Let us suppose that $\mathbf G_1$ and $\mathbf G_2$ are split. There is a unique bijection $\vartheta_a$ from the simple roots of $G_1$ to those of $G_2$ such that, for every proper rational parabolic subgroup
$P$ of $G_1$,
\begin{equation}\label{eq:parabolic-types}
    \text{if } P \text{ has type } I, \text{ then } a(P) \text{ has type } \{s_{\vartheta_a(\alpha)} \mid s_{\alpha} \in I\}.
\end{equation}
Indeed, the uniqueness follows by taking $P$ to be a rational parabolic subgroup of type $\{s_{\alpha}\}$ for each simple root $\alpha$, which we can do since $\mathbf G_1$ is split. These parabolics are proper since the relative semisimple rank is at least $2$. For the existence, we choose compatible Borel subgroups and split maximal tori for $u$. The isogeny $u$ induces a bijection between the simple roots of $G_1$ and $G_2$, characterized by the condition $u({}^{\tau}U_{\alpha}) = U_{\vartheta_a(\alpha)}$ for every simple root $\alpha$ of $G_1$. Then $\vartheta_a$ satisfies \eqref{eq:parabolic-types} by considering the standard rational parabolic subgroups and the relation $a(P) = u({}^{\tau}P)$.

We claim that $u$ is an isomorphism if and only if $\vartheta_a$ preserves the Cartan matrix, that is if and only if for all simple roots $\alpha, \beta$ of $G_1$ we have
\begin{equation*}
    \langle \vartheta_a(\beta), \vartheta_a(\alpha)^{\vee} \rangle = \langle \beta, \alpha^{\vee} \rangle.
\end{equation*}
The direct implication is clear. For the converse, we extend the chosen pairs of Borel subgroups and maximal tori to pinnings compatible with $u$, as explained in \cite{gortz_deligne-lusztig_2026} Section 1.2. This is possible because $u$ is an isogeny. By \cite{gortz_deligne-lusztig_2026} Equation (1.1), for each simple root $\alpha$ of $G_1$ there is a power $n_{\alpha}$ of $p$, possibly equal to $1$, such that
\begin{equation*}
    u^*(\vartheta_a(\alpha)) = n_{\alpha} \alpha, \qquad u_*(\alpha^{\vee}) = n_{\alpha} \vartheta_a(\alpha)^{\vee}.
\end{equation*}
Thus for any two simple roots $\alpha, \beta$ we have
\begin{equation*}
    n_{\beta} \langle \beta, \alpha^{\vee} \rangle = \langle u^*(\vartheta_a(\beta)), \alpha^{\vee} \rangle = \langle \vartheta_a(\beta), u_*(\alpha^{\vee}) \rangle = n_{\alpha} \langle \vartheta_a(\beta), \vartheta_a(\alpha)^{\vee} \rangle.
\end{equation*}
Thus, by hypothesis we obtain $n_{\alpha} = n_{\beta}$ whenever $\alpha$ and $\beta$ are adjacent. Since the absolute Dynkin diagram is connected, all the $n_{\alpha}$ are equal. Choose a simple root $\alpha$ such that $\vartheta_a(\alpha)$ is short. By the definition of a special isogeny in \cite{tits_buildings_1974} Paragraph 5.7.3 $u^*(\vartheta_a(\alpha)) = n_{\alpha}\alpha$ is a root. Since the absolute root system of $G_1$ is reduced, we deduce that $n_{\alpha} = 1$ and hence that all the $n_{\alpha}$ are equal to $1$. Since both groups are adjoint, their simple roots form bases of their character lattices. Thus $u$ induces an isomorphism of based root data and is itself an isomorphism by \cite{gortz_deligne-lusztig_2026} Theorem 1.1.

\begin{proposition}\label{prop:building-automorphisms}
    Suppose that $G$ is adjoint and absolutely simple and that $r \geq 2$. Let $a \in \mathrm{Aut}(\mathscr B(G, F))$.
    \begin{enumerate}
        \item Suppose that $\phi = 1$ and that $\vartheta_a$ preserves the Cartan matrix. Then
        \begin{equation*}
            a = g \gamma \mathrm{Fr}_p^e, \qquad \text{for some } g \in G^F, \gamma \in \mathrm{Aut}(\Delta), e \in \mathbb{Z}/f\mathbb{Z}.
        \end{equation*}
        \item Suppose that $\phi \not = 1$. Then
        \begin{equation*}
            a = g \mathrm{Fr}_p^e, \qquad \text{for some } g \in G^F, e \in \mathbb{Z}/fd\mathbb{Z}.
        \end{equation*}
    \end{enumerate}
\end{proposition}

Here $g$ acts by conjugation on the rational parabolic subgroups and $\gamma$ acts through its pinned lift.

\begin{proof}
We write $\mathbf G$ for the group over $\mathbb F_q$ defined by the rational structure $F$ on $G$. By \cite{tits_buildings_1974} Theorem 5.8, $a$ is induced by an automorphism $\tau$ of $\mathbb F_q$ and a special $\mathbb F_q$-isogeny $u : {}^\tau\mathbf G \longrightarrow \mathbf G$. By assumption and by the preceding discussion, $u$ is necessarily an isomorphism in both cases.

Let us write $\tau(z) = z^{p^e}$ for some $0 \leq e < f$ and let $\widetilde{\tau}$ be the automorphism of $k$ given by the same formula. We use the split $\mathbb F_p$-structure determined by the pinning to identify ${}^{\widetilde{\tau}}G$ with $G$. Under this identification the map $x \mapsto {}^{\widetilde{\tau}} x$ on $k$-rational points is $F_p^e$. Thus the base change $u_k : {}^{\widetilde{\tau}}G \xrightarrow{\sim} G$ gives a $k$-automorphism $v$ of $G$ such that $a(P) = v(F_p^e(P))$ for every proper rational parabolic subgroup $P$ of $G$. Since $\widetilde{\tau}$ commutes with $z \mapsto z^q$ and since $u$ is defined over $\mathbb F_q$, we have
\begin{equation*}
    \forall x \in G(k), \qquad v(F(F^e_p(x))) = v(F_p^e(F(x))) =  u_k({}^{\widetilde{\tau}}F(x)) = F(u_k({}^{\widetilde{\tau}}x)) = F(v(F_p^e(x))).
\end{equation*}
As $F_p^e$ is bijective on $G(k)$, it follows that $v F = F v$.

Let $\gamma \in \mathrm{Aut}(\Delta)$ be the automorphism of the absolute Dynkin diagram of $G$ induced by $v$. We still write $\gamma$ for its pinned lift. Since $vF = Fv$ we deduce that $\gamma \phi = \phi \gamma$ as automorphisms of the Dynkin diagram, and thus also as pinned automorphisms of $G$. Since $\gamma$ also commutes with $F_q$, it commutes with $F = \phi \circ F_q$. Now, by \cite{tits_buildings_1974} Paragraph 5.7.2, $v \circ \gamma^{-1}$ is inner as it acts trivially on the Dynkin diagram. Since $G$ is adjoint, there is a unique $g \in G(k)$ such that $v = \mathrm{Int}(g) \circ \gamma$, where $\mathrm{Int}(g)$ denotes conjugation by $g$. Since both $v$ and $\gamma$ commute with $F$, we deduce that $\mathrm{Int}(g) = \mathrm{Int}(F(g))$, and hence $F(g) = g$ because $G$ is adjoint. Thus $a = g \gamma \mathrm{Fr}_p^e$ with $g \in G^F$.

This proves the assertion if $\phi = 1$. Suppose now that $\phi \not = 1$. Since the absolute Dynkin diagram is connected, its automorphism group has order two or is isomorphic to $\mathfrak S_3$. The latter only happens in type $D_4$. In either case the centralizer of $\phi$ is generated by $\phi$. Thus we can write $\gamma = \phi^{-j}$ for some $0 \leq j < d$, and we deduce that $a = g \mathrm{Fr}_p^{e+fj}$ by \eqref{eq:field-diagram-action}. The exponent can then be taken modulo $fd$.
\end{proof}

\begin{lemma}\label{lem:building-recognition}
    For $i = 1, 2$ let $G_i$ be an absolutely simple adjoint group over $k$ equipped with a Frobenius morphism $F_i$ defining an $\mathbb F_{q_i}$-structure, where $q_i$ is a power of $p$. Fix an $F_i$-stable pinning of $G_i$ and let $\phi_i$ denote the action of $F_i$ on its absolute Dynkin diagram. Assume that both groups have relative semisimple rank at least two and let $a : \mathscr B(G_1, F_1) \xrightarrow{\sim} \mathscr B(G_2, F_2)$ be a simplicial isomorphism.
    \begin{enumerate}
        \item We have $q_1 = q_2$.
        \item Suppose that at least one of $\phi_1$ and $\phi_2$ is nontrivial, or that $\phi_1 = \phi_2 = 1$ and $\vartheta_a$ preserves the Cartan matrix. Then there is an isomorphism $\delta$ from the absolute based root datum of $G_1$ to that of $G_2$ such that $\delta \phi_1 = \phi_2 \delta$.
    \end{enumerate}
\end{lemma}

\begin{proof}
For $i = 1, 2$ write $\mathbf G_i$ for the group over $\mathbb F_{q_i}$ defined by $F_i$. By \cite{tits_buildings_1974} Theorem 5.8, $a$ is induced by a field isomorphism $\tau : \mathbb F_{q_1} \xrightarrow{\sim} \mathbb F_{q_2}$ and a special $\mathbb F_{q_2}$-isogeny $u : {}^\tau\mathbf G_1 \longrightarrow \mathbf G_2$. In particular $q_1 = q_2$ which proves (1). We write $q$ for this common value.

Under the hypotheses of (2), the discussion preceding Proposition \ref{prop:building-automorphisms} shows that $u$ is necessarily an isomorphism. Choose an automorphism $\widetilde{\tau}$ of $k$ extending $\tau$. By scalar extension, we have an isomorphism $u_k : {}^{\widetilde{\tau}}G_1 \xrightarrow{\sim} G_2$. This induces an isomorphism $\delta$ of the absolute Dynkin diagrams of $G_1$ and $G_2$. Explicitly, a vertex of the absolute diagram of $G_1$ is the conjugacy class $[P]$ of a maximal proper parabolic subgroup $P$ of $G_1$, and $\delta$ is given by $\delta([P]) = [u_k({}^{\widetilde{\tau}}P)]$. Since $\widetilde{\tau}$ commutes with $x \mapsto x^q$ and $u$ is defined over $\mathbb F_q$, we have
\begin{equation*}
    \delta(\phi_1([P])) = [u_k({}^{\widetilde{\tau}}(F_1(P)))] = [F_2(u_k({}^{\widetilde{\tau}}P))] = \phi_2(\delta([P])).
\end{equation*}
Finally, since $G_1$ and $G_2$ are adjoint their simple roots form bases of their character lattices. Thus $\delta$ extends uniquely to an isomorphism of absolute based root data satisfying $\delta \phi_1 = \phi_2 \delta$ as desired.
\end{proof}

\subsection{The \texorpdfstring{$F$}{F}-simple case}\label{subsec:f-simple-case}

We assume for the moment that $r \geq 2$ and that $G$ is adjoint and $F$-simple, that is $F$ permutes the simple factors of $G$ transitively. We also assume that no edge of the absolute Dynkin diagram of $G$ has multiplicity $q$. We number the simple factors so that
\begin{equation}\label{eq:cyclic-simple-factors}
    G = H_0 \times \cdots \times H_{b-1}, \qquad F(H_j) = H_{j+1},
\end{equation}
with indices taken modulo $b$. The split Frobenius $F_p$ preserves each factor so $\phi(H_j) = H_{j+1}$ by \eqref{eq:frobenius-pinning}. Let $\Delta_0 \subseteq \Delta$ be the set of simple reflections of $H_0$ and let $\sigma$ be the restriction of $\phi^b$ to $H_0$. The $\mathbb F_{q^b}$-structure on $H_0$ is given by $F^b_{|H_0} = (F_p^{fb})_{|H_0} \circ \sigma$. Each $\phi$-orbit in $\Delta$ meets $\Delta_0$ in a single $\sigma$-orbit. In particular $(H_0, F^b)$ has relative semisimple rank $r$. Moreover $d = b \cdot \mathrm{ord}(\sigma)$. By projecting to $H_0$ we have isomorphisms
\begin{equation*}
    G^F \xrightarrow{\sim} H_0^{F^b}, \qquad \mathscr B(G, F) \xrightarrow{\sim} \mathscr B(H_0, F^b).
\end{equation*}
Suppose first that $\sigma = 1$. We explain how one can recover the Cartan matrix of $H_0$ from the self-intersection numbers computed in Proposition \ref{prop:normal-degrees}.

Let $\alpha_0, \beta_0$ be two distinct simple roots of $H_0$. Each of their $\phi$-orbits has length $b$ and meets the set of simple roots of $H_0$ only once. Let $\alpha, \beta$ be the unique simple roots of $G$ belonging to the $\phi$-orbits of $\alpha_0$ and $\beta_0$ respectively, and such that $s_{\alpha}, s_{\beta} \in \mathrm{Supp}(c)$. Let $P \subseteq P'$ be rational parabolic subgroups of $G$ of types $I_{\alpha}$ and $I_{\alpha} \cup I_{\beta}$ respectively. Up to conjugating $P$ and $P'$ by an element of $G^F$, we may assume that $P$ contains $B$ and hence that both parabolic subgroups are standard. Since the roots in the $\phi$-orbit of $\alpha$ belong to distinct simple factors, $\Phi_{I_{\alpha}}$ has type $A_1^b$. Thus $m_{\alpha} = b$ and $t_{\alpha} = 1$. By \eqref{eq:degree-cocharacter} and Proposition \ref{prop:normal-degrees} we obtain
\begin{equation*}
    \deg N_{\overline{C_P} / \overline{C_{P'}}} = \sum_{j = \epsilon}^{b-1+\epsilon} q^j \langle \beta, \phi^j(\alpha^{\vee}) \rangle,
\end{equation*}
where $\epsilon = 1$ if $s_{\alpha}$ precedes $s_{\beta}$ in the chosen expression for $c$ and $\epsilon = 0$ otherwise.

Among these $b$ consecutive indices there is a unique $j$ such that $\phi^j(\alpha)$ and $\beta$ belong to the same simple factor. If this factor is $H_i$, then $\phi^{-i}$ sends these two roots to $\alpha_0$ and $\beta_0$ respectively. Since all the other terms vanish we have
\begin{equation}\label{eq:cartan-from-degree}
    \deg N_{\overline{C_P} / \overline{C_{P'}}} = q^j \langle \beta_0, \alpha_0^{\vee} \rangle.
\end{equation}
If the degree is zero then $\langle \beta_0, \alpha_0^{\vee} \rangle = 0$. Otherwise $\langle \beta_0, \alpha_0^{\vee} \rangle$ is equal to $-1$, $-2$ or $-3$, the last two values occurring only along double and triple edges respectively. Since no edge has multiplicity $q$, $\langle \beta_0, \alpha_0^{\vee} \rangle$ can not possibly be divisible by $q$. Thus dividing $\deg N_{\overline{C_P} / \overline{C_{P'}}}$ by the largest possible power of $q$ gives $\langle \beta_0, \alpha_0^{\vee} \rangle$.

We now return to an arbitrary $\sigma$. Let $c'$ be another Coxeter element for $(G, F)$ and let $(\overline{X'}, D')$ be the smooth compactification of the associated Coxeter variety $X' = X_G(c')$. Let
\begin{equation*}
    a : (\overline X, D) \xrightarrow{\sim} (\overline{X'}, D')
\end{equation*}
be a $k$-isomorphism. By \eqref{eq:boundary-intersection} it induces a simplicial automorphism of $\mathscr B(G, F)$ which we still denote by $a$. By projecting to $H_0$ we also regard $a$ as an automorphism of $\mathscr B(H_0, F^b)$.

Suppose that $\sigma = 1$ and let $\alpha_0, \beta_0$ and $P \subseteq P'$ be as above. By \eqref{eq:parabolic-types} the projections of $a(P)$ and $a(P')$ to $H_0$ have types
\begin{equation*}
    \{s_{\vartheta_a(\alpha_0)}\} \quad \text{and} \quad \{s_{\vartheta_a(\alpha_0)}, s_{\vartheta_a(\beta_0)}\}
\end{equation*}
respectively, where we take $a(G) = G$ if $P' = G$. Since $a$ sends $\overline{C_P}$ and $\overline{C_{P'}}$ to $\overline{C'_{a(P)}}$ and $\overline{C'_{a(P')}}$ respectively, we have
\begin{equation*}
    \deg N_{\overline{C_P} / \overline{C_{P'}}} = \deg N_{\overline{C'_{a(P)}} / \overline{C'_{a(P')}}}.
\end{equation*}
Applying \eqref{eq:cartan-from-degree} to $c$ and $c'$, we deduce that
\begin{equation*}
    \langle \vartheta_a(\beta_0), \vartheta_a(\alpha_0)^{\vee} \rangle = \langle \beta_0, \alpha_0^{\vee} \rangle.
\end{equation*}
Thus $\vartheta_a$ preserves the Cartan matrix of $H_0$.

We may therefore apply Proposition \ref{prop:building-automorphisms} to $(H_0, F^b)$ with $q^b = p^{fb}$, using (1) if $\sigma = 1$ and (2) otherwise. Since $d = b \cdot \mathrm{ord}(\sigma)$ we obtain
\begin{equation*}
    a = g \gamma \mathrm{Fr}_p^e, \qquad \text{for some } g \in G^F \text{ and } 0 \leq e < fd,
\end{equation*}
where $\gamma = 1$ if $\sigma \not = 1$. If $\sigma = 1$, the proposition gives an element $\gamma_0 \in \mathrm{Aut}(\Delta_0)$ which we extend to $\gamma \in \mathrm{Aut}(\Delta)$ by setting
\begin{equation*}
    \forall 0 \leq j < b, \qquad \gamma_{|H_j} = \phi^j \circ \gamma_0 \circ \phi^{-j}.
\end{equation*}
Since $\sigma = \phi^b_{|H_0} = 1$ in this case, we have $\gamma \phi = \phi \gamma$. Thus in both cases $\gamma$ commutes with $\phi$ and with $F$.

For each $s_{\alpha} \in \mathrm{Supp}(c)$, recall that $I_{\alpha}$ denotes its $\phi$-orbit and that $m_{\alpha} = |I_{\alpha}|$. Since $\mathrm{Supp}(c')$ contains exactly one simple reflection in $\gamma(I_{\alpha})$, there is a unique integer $0 \leq h_{\alpha} < m_{\alpha}$ such that
\begin{equation}\label{eq:selected-roots}
    \mathrm{Supp}(c') \cap \gamma(I_{\alpha}) = \left\{s_{\phi^{h_{\alpha}}(\gamma(\alpha))} \right\}.
\end{equation}

\begin{lemma}\label{lem:root-congruence}
    For every $s_{\alpha} \in \mathrm{Supp}(c)$, we have
    \begin{equation*}
        e + f h_{\alpha} \equiv 0 \pmod{f m_{\alpha}}.
    \end{equation*}
\end{lemma}

\begin{proof}
By composing $a$ with $g^{-1}$ on the target, we obtain an isomorphism $(\overline X, D) \xrightarrow{\sim} (\overline{X'}, D')$ whose induced action on the building is $\gamma \mathrm{Fr}_p^e$. Since $F_p$ fixes every standard parabolic subgroup, this building automorphism sends $P_{I_{\alpha}}$ to $P_{\gamma(I_{\alpha})}$. By \eqref{eq:boundary-intersection}, we deduce that $g^{-1} \circ a$ sends $\overline{C_{P_{I_{\alpha}}}}$ to $\overline{C'_{P_{\gamma(I_{\alpha})}}}$. For each rational Borel subgroup $B' \subseteq P_{I_{\alpha}}$, it sends the point $C_{B'}$ to $C'_{\gamma(F_p^e(B'))}$.

Recall from Subsection \ref{subsec:compactification} that $C_{P_{I_{\alpha}}}$ consists of the Borel subgroups $B' \subseteq P_{I_{\alpha}}$ satisfying $\mathrm{pos}(B', F(B')) = s_{\alpha}$. The pinned automorphism $\phi^{h_{\alpha}} \gamma$ commutes with $F$, sends $P_{I_{\alpha}}$ to $P_{\gamma(I_{\alpha})}$, and sends $s_{\alpha}$ to $s_{\phi^{h_{\alpha}}(\gamma(\alpha))}$. By \eqref{eq:selected-roots}, it therefore maps $C_{P_{I_{\alpha}}}$ isomorphically onto $C'_{P_{\gamma(I_{\alpha})}}$. Thus $(\phi^{h_{\alpha}} \gamma)^{-1} \circ g^{-1} \circ a$ restricts to an automorphism of $\overline{C_{P_{I_{\alpha}}}}$ stabilizing $C_{P_{I_{\alpha}}}$. For each rational Borel subgroup $B' \subseteq P_{I_{\alpha}}$, we can follow the boundary point $C_{B'}$ under these two maps
\begin{equation*}
    C_{B'} \xmapsto{g^{-1} \circ a} C'_{\gamma(F_p^e(B'))} \xmapsto{(\phi^{h_{\alpha}} \gamma)^{-1}} C_{\phi^{-h_{\alpha}}(F_p^e(B'))} = C_{F_p^{e + f h_{\alpha}}(B')},
\end{equation*}
where we used that $\gamma$ commutes with $\phi$ and that $\phi^{-1} = \mathrm{Fr}_p^f$ on the rational Borel subgroups by \eqref{eq:field-diagram-action}.

Let $L \coloneq L_{P_{I_{\alpha}}}^{\mathrm{ad}}$ be the adjoint group of the Levi quotient of $P_{I_{\alpha}}$. By Lemma \ref{lem:rank-one-geometry} and its proof, $\overline{C_{P_{I_{\alpha}}}}$ is isomorphic to the compactified Coxeter variety $\overline X_L(s_{\alpha})$, and the boundary point $C_{B'}$ corresponds to the Borel subgroup of $L$, image of $B'$ under $P_{I_{\alpha}} \to L$. The group $L$ with its $\mathbb F_q$-structure induced from $F$ has relative semisimple rank equal to one, so by Corollary \ref{cor:rank-one} the automorphism of $\overline{C_{P_{I_{\alpha}}}}$ induced by $(\phi^{h_{\alpha}} \gamma)^{-1} \circ g^{-1} \circ a$ coincides with the action of some $l \in L^F$. Its action on the rational Borel subgroups of $L$ is therefore
\begin{equation}\label{eq:action-on-borels}
    \forall B' \in \mathcal B(L)^F, \qquad l B' l^{-1} = F_p^{e + fh_{\alpha}}(B').
\end{equation}
Here $F_p$ on $L$ is the Frobenius of the split $\mathbb F_p$-structure induced by $F_p$ on $G$, given that $P_{I_{\alpha}}$ is fixed by $F_p$. By Corollary \ref{cor:rank-one} and Proposition \ref{prop:faithful-action}, we have 
\begin{equation*}
    L^F \xrightarrow{\sim} \mathrm{Aut}_k(X_L(s_{\alpha})) \hookrightarrow \mathrm{Aut}(\mathscr B(L, F)) \simeq \mathrm{Bij}(\mathcal B(L)^F),
\end{equation*}
the last isomorphism following from the fact that $(L, F)$ has relative semisimple rank equal to one. Thus the action of $L^F$ on $\mathcal B(L)^F$ is faithful. 

Let $B_L$ and $T_L$ be the images of $B$ and $T$ in $L$, and let $B_L^-$ be the Borel subgroup opposite to $B_L$ with respect to $T_L$. Since $F_p$ fixes both $B_L$ and $B_L^-$, the element $l$ normalizes both of them. Hence $l \in B_L^F \cap (B_L^-)^F = T_L^F$. For each $t \in T_L^F$, $l$ and $t$ commute so that by a direct computation using \eqref{eq:action-on-borels}, we find out that $F_p^{e + fh_{\alpha}}(t)$ and $t$ induce the same action on $\mathcal B(L)^F$. Since the action is faithful, we obtain 
\begin{equation*}
    \forall t \in T_L^F, \qquad F_p^{e + fh_{\alpha}}(t) = t.
\end{equation*}
It remains to compute the order of $F_p$ on $T_L^F$. Since $L$ is adjoint, its simple roots $\alpha, \phi(\alpha), \ldots, \phi^{m_{\alpha}-1}(\alpha)$ form a basis of $X^*(T_L)$. For $t \in T_L$, the identity $F = F_q \circ \phi$ gives
\begin{equation*}
    \forall 0 \leq j < m_{\alpha}, \qquad \phi^{j+1}(\alpha)(F(t)) = \left(\phi^j(\alpha)(t) \right)^q.
\end{equation*}
Since $\phi^{m_{\alpha}}(\alpha) = \alpha$, these equations give mutually inverse isomorphisms
\begin{equation*}
    \begin{aligned}
        T_L^F &\longrightarrow \mathbb{F}_{q^{m_{\alpha}}}^{\times}, & t & \longmapsto \alpha(t),\\
        \mathbb{F}_{q^{m_{\alpha}}}^{\times} & \longrightarrow T_L^F, & z & \longmapsto (z, z^q, \ldots, z^{q^{m_{\alpha}-1}}).
    \end{aligned}
\end{equation*}
Since $F_p$ acts on $T_L$ via $t \mapsto t^p$, we deduce that the restriction of $F_p$ to $T_L^F$ has order $fm_{\alpha}$. This proves that $e + f h_{\alpha} \equiv 0 \pmod{f m_{\alpha}}$. 
\end{proof}

In particular, $e = fn$ for some integer $n$. Consider $\delta \coloneq \phi^{-n} \gamma \in \mathrm{Aut}(\Delta)$. Then $\delta$ commutes with $\phi$ and we claim that 
\begin{equation*}
    \mathrm{Supp}(\delta(c)) = \mathrm{Supp}(c').
\end{equation*}
Indeed, we have $h_{\alpha} \equiv -n \pmod{m_{\alpha}}$ for each $s_{\alpha} \in \mathrm{Supp}(c)$. Hence $\delta(\alpha) = \phi^{h_{\alpha}}(\gamma(\alpha))$ and we conclude by \eqref{eq:selected-roots}. Finally, by \eqref{eq:field-diagram-action} we have $a = g \gamma \mathrm{Fr}_p^e = g \gamma \phi^{-n} = g \delta$ in $\mathrm{Aut}(\mathscr B(G, F))$.

\begin{proposition}\label{prop:factor-isomorphism}
    For $i = 1, 2$ let $G_i$ be an adjoint group over $k$ equipped with a Frobenius morphism $F_i$ defining an $\mathbb F_q$-structure. Assume that $G_i$ is $F_i$-simple and fix an $F_i$-stable pinning. Let $c_i$ be a Coxeter element for $(G_i, F_i)$, let $\overline{X_i}$   be the smooth compactification of the Coxeter variety $X_i \coloneq X_{G_i}(c_i)$ and let $D_i \coloneq \overline{X_i} \setminus X_i$. Suppose that neither of the absolute Dynkin diagrams of $G_1$ and $G_2$ has an edge of multiplicity $q$. Then every $k$-isomorphism
    \begin{equation*}
        a : (\overline{X_1}, D_1) \xrightarrow{\sim} (\overline{X_2}, D_2)
    \end{equation*}
    has the form $a = g \delta$, where $g \in G_2^{F_2}$ and $\delta : G_1 \xrightarrow{\sim} G_2$ is an isomorphism preserving the chosen pinnings and satisfying $\delta F_1 = F_2 \delta$ and $\delta(c_1) = c_2$. 
\end{proposition}

Here $g \delta$ denotes the restriction to $\overline{X_1}$ of the map $\mathcal B(G_1) \to \mathcal B(G_2)$ given by $B' \mapsto g \delta(B') g^{-1}$, as in Subsection \ref{subsec:natural-actions}.

\begin{proof}
Since $\dim \overline{X_i}$ is the relative semisimple rank of $(G_i, F_i)$, the two groups have the same relative rank $r$. We write $F_i = F_{q, i} \circ \phi_i$ where $F_{q, i}$ is the split Frobenius morphism determined by the pinning of $G_i$ and $\phi_i$ is the pinned lift of the action of $F_i$ on its absolute Dynkin diagram. As in \eqref{eq:cyclic-simple-factors} we write
\begin{equation*}
    G_i = H_{i, 0} \times \cdots \times H_{i, b_i-1}, \qquad F_i(H_{i, j}) = H_{i, j+1},
\end{equation*}
where the $H_{i, j}$ are the simple factors of $G_i$ and the indices $j$ are taken modulo $b_i$. We write $\sigma_i \coloneq (\phi_i^{b_i})_{|H_{i, 0}}$. 

In case we know that $b_1 = b_2 = b$, then a pinned isomorphism $\theta_0 : H_{1,0} \xrightarrow{\sim} H_{2,0}$ satisfying $\theta_0 \sigma_1 = \sigma_2 \theta_0$ extends to a pinned isomorphism $\delta_0 : G_1 \xrightarrow{\sim} G_2$ by setting
\begin{equation*}
    \forall 0 \leq j < b, \qquad (\delta_0)_{|H_{1, j}} = \phi_2^j \circ \theta_0 \circ \phi_1^{-j}.
\end{equation*}
It automatically satisfies $\delta_0 F_1 = F_2 \delta_0$.

\textbf{Case 1:} Suppose that $r = 1$. By Lemma \ref{lem:rank-one-geometry} applied with $P = G_i$ there are two possibilities. If $H_{i, 0}$ has type $A_1$, then $\sigma_i = 1$ and $(\overline{X_i}, D_i) \simeq (\mathbb P^1, \mathbb P^1(\mathbb F_{q^{b_i}}))$. If $H_{i, 0}$ has type $A_2$, then $\sigma_i$ exchanges its two simple roots and $(\overline{X_i}, D_i) \simeq (H_{q^{b_i}}, H_{q^{b_i}}(\mathbb F_{q^{2b_i}}))$. Since $a$ preserves the genus, the same case occurs for both groups. In either case, the equality $|D_1(k)| = |D_2(k)|$ gives $b_1 = b_2$. We can choose a pinned isomorphism $\theta_0$ as above and consider the associated extension $\delta_0 : G_1 \xrightarrow{\sim} G_2$. Both $\delta_0(c_1)$ and $c_2$ are simple reflections of $G_2$, and all the simple reflections of $G_2$ lie in the same $\phi_2$-orbit. Thus, for some $j$ the pinned isomorphism $\delta \coloneq \phi_2^j \circ \delta_0$ satisfies $\delta(c_1) = c_2$. Now $a \circ \delta^{-1}$ is an automorphism of $(\overline{X_2}, D_2)$ so Corollary \ref{cor:rank-one} gives $a = g \delta$ for some $g \in G_2^{F_2}$.

\textbf{Case 2:} Suppose now that $r \geq 2$. By \eqref{eq:boundary-intersection} the isomorphism $a$ induces a simplicial isomorphism $\mathscr B(G_1, F_1) \xrightarrow{\sim} \mathscr B(G_2, F_2)$. By projecting to the first factors we obtain
\begin{equation*}
    a : \mathscr B(H_{1, 0}, F_1^{b_1}) \xrightarrow{\sim} \mathscr B(H_{2, 0}, F_2^{b_2}).
\end{equation*}
By Lemma \ref{lem:building-recognition} (1), we have $q^{b_1} = q^{b_2}$ and therefore $b_1 = b_2$.

Suppose that $\sigma_1 = \sigma_2 = 1$. Let $\alpha_0, \beta_0$ be two distinct simple roots of $H_{1, 0}$ and let $P \subseteq P'$ be rational parabolic subgroups of $G_1$ whose projections to $H_{1, 0}$ have types $\{s_{\alpha_0}\}$ and $\{s_{\alpha_0}, s_{\beta_0}\}$ respectively. By \eqref{eq:parabolic-types} and \eqref{eq:cartan-from-degree}, for some $j, j' \geq 0$ we have
\begin{equation*}
    q^j \langle \beta_0, \alpha_0^{\vee} \rangle = \deg N_{\overline{C_P} / \overline{C_{P'}}} = \deg N_{\overline{C_{a(P)}} / \overline{C_{a(P')}}} = q^{j'} \langle \vartheta_a(\beta_0), \vartheta_a(\alpha_0)^{\vee} \rangle,
\end{equation*}
where the second equality follows from \eqref{eq:boundary-intersection}. If these degrees are $0$ then $\langle \beta_0, \alpha_0^{\vee} \rangle = \langle \vartheta_a(\beta_0), \vartheta_a(\alpha_0)^{\vee} \rangle = 0$. Otherwise, by the argument following \eqref{eq:cartan-from-degree} we must have $j = j'$ and therefore $\langle \beta_0, \alpha_0^{\vee} \rangle = \langle \vartheta_a(\beta_0), \vartheta_a(\alpha_0)^{\vee} \rangle$. Thus $\vartheta_a$ preserves the Cartan matrix.

In all cases we may now apply Lemma \ref{lem:building-recognition} (2). We obtain an isomorphism of the absolute based root data of $H_{1, 0}$ and $H_{2, 0}$ compatible with $\sigma_1$ and $\sigma_2$. It induces a pinned isomorphism $\theta_0 : H_{1, 0} \xrightarrow{\sim} H_{2, 0}$ satisfying $\theta_0 \sigma_1 = \sigma_2 \theta_0$, and we write $\delta_0$ for its extension as above. The resulting isomorphism $\delta_0 : G_1 \xrightarrow{\sim} G_2$ induces an isomorphism
\begin{equation*}
    \delta_0 : (\overline{X_1}, D_1) \xrightarrow{\sim} (\overline{X_2'}, D_2'),
\end{equation*}
where $(\overline{X_2'}, D_2')$ is the compactification and the boundary of the Coxeter variety $X_2' \coloneq X_{G_2}(\delta_0(c_1))$. Thus $a \circ \delta_0^{-1}$ is an isomorphism $(\overline{X_2'}, D_2') \xrightarrow{\sim} (\overline{X_2}, D_2)$ and we can apply Lemma \ref{lem:root-congruence} and the conclusion following the proof. We deduce that there exists $g \in G_2^{F_2}$ and a pinned automorphism $\eta$ of $G_2$ commuting with $\phi_2$ such that
\begin{equation*}
    \mathrm{Supp}(\eta \delta_0(c_1)) = \mathrm{Supp}(c_2),
\end{equation*}
and $a \circ \delta_0^{-1}$ induces $g \eta$ on $\mathscr B(G_2, F_2)$.

We take $\delta \coloneq \eta \circ \delta_0$. Then $\delta F_1 = F_2 \delta$, and $g^{-1} \circ a$ and $\delta$ induce the same simplicial isomorphism between the buildings of $G_1$ and of $G_2$. For every proper rational parabolic subgroup $P$ of $G_1$, the map $g^{-1} \circ a$ sends $\overline{C_{P}} \subset \overline{X_1}$ to $\overline{C_{\delta(P)}} \subset \overline{X_2}$. If $P$ has type $I$ then $\delta(P)$ has type $\delta(I)$. Thus, by Proposition \ref{prop:coxeter-order} we have $\delta(c_1) = c_2$. It follows that $g \delta$ induces an isomorphism $(\overline{X_1}, D_1) \xrightarrow{\sim} (\overline{X_2}, D_2)$, and $(g \delta)^{-1} \circ a$ acts trivially on $\mathscr B(G_1, F_1)$. By Proposition \ref{prop:faithful-action} we deduce that $a = g\delta$.
\end{proof}

\subsection{The general case}\label{subsec:products}

We go back to the general case. We will apply Proposition \ref{prop:factor-isomorphism} to the $F$-simple factors of $G_{\mathrm{ad}}$.

\begin{proposition}\label{prop:pair-automorphisms}
    Suppose that no edge of the absolute Dynkin diagram of $G$ has multiplicity $q$. The natural action induces an isomorphism
    \begin{equation*}
        G_{\mathrm{ad}}^F \rtimes \Omega_{F,c} \xrightarrow{\sim} \mathrm{Aut}_k(\overline X, D).
    \end{equation*}
\end{proposition}

\begin{proof}
If $r = 0$ then $G$ is a torus and both groups are trivial. If $r = 1$ the assertion follows from Corollary \ref{cor:rank-one}. We may therefore assume that $r \geq 2$. By the identification $\mathcal B(G) \simeq \mathcal B(G_{\mathrm{ad}})$ as in Subsection \ref{subsec:natural-actions} we may also assume that $G$ is adjoint.

By putting together the absolute simple factors of $G$ according to their $F$-orbits, we have a decomposition $G = G_1 \times \cdots \times G_m$ into $F$-simple factors. We equip each $G_i$ with the induced pinning and continue to write $F$ for its Frobenius. The projection of $c$ to the Weyl group of $G_i$ is a Coxeter element $c_i$ for $(G_i, F)$. Let $\overline{X_i}$ be the closure of the Coxeter variety $X_i \coloneq X_{G_i}(c_i)$ in $\mathcal B(G_i)$ and put $D_i \coloneq \overline{X_i} \setminus X_i$. Under the identification $\mathcal B(G) = \prod_i \mathcal B(G_i)$ the relative position of two Borel subgroups is computed in each factor separately, so $X = \prod_i X_i$. By taking closures, we have
\begin{equation}
    (\overline X, D) \simeq \left(\prod_{i = 1}^m \overline{X_i},\, \bigcup_{i = 1}^m \mathrm{pr}_i^{-1}(D_i)\right),
\end{equation}
where $\mathrm{pr}_i: \overline X \to \overline{X_i}$ denotes the projection. 

Every rational parabolic subgroup of $G$ is a product $P = \prod_i P_i$ of rational parabolic subgroups $P_i$ of $G_i$. If $C_{P_i} \subseteq \overline{X_i}$ denotes the stratum indexed by $P_i$, the definition in Subsection \ref{subsec:compactification} gives $C_P = \prod_i C_{P_i}$. This also identifies the rational building of $G$ with the simplicial join of the rational buildings of the $G_i$'s as follows
\begin{equation*}
    \mathscr B(G, F) \simeq \mathscr B(G_1, F) * \cdots * \mathscr B(G_m, F).
\end{equation*}
In other words, the simplex corresponding to $P$ is the union of the simplices corresponding to $P_i$.

Each building $\mathscr B(G_i, F)$ is irreducible. Indeed, let $b_i$ be the number of absolute simple factors of $G_i$ and let $H$ be one of them. As in Subsection \ref{subsec:f-simple-case}, we have an identification $\mathscr B(G_i, F) \simeq \mathscr B(H, F^{b_i})$. Since $H$ is absolutely simple and has positive relative rank, its building is irreducible by \cite{tits_moufang_2002}, the paragraph just before Definition 41.9. In particular it admits no nontrivial decomposition as a simplicial join.

Let $a \in \mathrm{Aut}_k(\overline X, D)$. We still write $a$ for its image in $\mathrm{Aut}(\mathscr B(G, F))$ via \eqref{eq:building-action}. For every $i$, by the definition of the join we have
\begin{equation*}
    a \left( \mathscr B(G_i, F) \right) = \Bigl( a \left( \mathscr B(G_i, F) \right) \cap \mathscr B(G_1, F) \Bigr) * \cdots * \Bigl( a \left( \mathscr B(G_i, F) \right) \cap \mathscr B(G_m, F) \Bigr).
\end{equation*}
Since the LHS is irreducible, exactly one of these intersections contains vertices. Thus $a$ maps each factor into a single factor. Applying the same argument to $a^{-1}$, we deduce that there is a permutation $\tau$ of $\{1, \ldots, m\}$ such that $a \in \mathrm{Aut}(\mathscr B(G, F))$ restricts to isomorphisms
\begin{equation*}
    a_i : \mathscr B(G_i, F) \xrightarrow{\sim} \mathscr B(G_{\tau(i)}, F).
\end{equation*}
Thus if $P = \prod_i P_i$ is a rational parabolic subgroup of $G$, we have 
\begin{equation}\label{eq:product-strata-action}
    a(C_P) = a \left( \prod_{i = 1}^m C_{P_i} \right) = \prod_{i = 1}^ m C_{a_{\tau^{-1}(i)}(P_{\tau^{-1}(i)})},
\end{equation}
where the $i$-th factor $C_{a_{\tau^{-1}(i)}(P_{\tau^{-1}(i)})}$ is a stratum in $\overline{X_i}$. We write $B_i \coloneq B \cap G_i$. For a fixed $i$, we take $P_i = G_i$ and $P_j = B_j$ for every $j \not = i$ in \eqref{eq:product-strata-action}. Since $a(G_i) = G_{\tau(i)}$ we obtain
\begin{equation*}
    a \left( X_i \times \prod_{j \neq i} C_{B_j} \right) = X_{\tau(i)} \times \prod_{j \neq  \tau(i)} C_{a_{\tau^{-1}(j)}(B_{\tau^{-1}(j)})}.
\end{equation*}
Thus $a$ also maps the closures of these two strata isomorphically onto one another. By projecting to the $\tau(i)$-th factor, we obtain a geometric isomorphism
\begin{equation*}
    \begin{aligned}
        a_i : (\overline{X_i}, D_i) & \xrightarrow{\sim} (\overline{X_{\tau(i)}}, D_{\tau(i)}),\\
        B'_i & \longmapsto \mathrm{pr}_{\tau(i)} \left( a(B_1, \ldots, B_{i-1}, B'_i, B_{i+1}, \ldots, B_m) \right).
    \end{aligned}
\end{equation*}
Moreover $a_i$ induces the simplicial isomorphism $a_i : \mathscr B(G_i, F) \xrightarrow{\sim} \mathscr B(G_{\tau(i)}, F)$ defined above. 

The absolute Dynkin diagram of each $G_i$ is a union of connected components of that of $G$, so it has no edge of multiplicity $q$. By Proposition \ref{prop:factor-isomorphism} we may therefore write $a_i = g_{\tau(i)} \delta_i$, where $g_{\tau(i)} \in G_{\tau(i)}^F$ and $\delta_i : G_i \xrightarrow{\sim} G_{\tau(i)}$ is a pinned isomorphism satisfying
\begin{equation*}
    \delta_i F = F\delta_i \quad \text{and} \quad \delta_i(c_i) = c_{\tau(i)}.
\end{equation*}
We take $g \coloneq (g_1, \ldots, g_m) \in G^F$ and we let $\delta$ be the pinned automorphism of $G$ whose restriction to $G_i$ is $\delta_i$. It commutes with $F$, hence with $\phi$ by \eqref{eq:frobenius-pinning}, and it fixes $c = (c_1, \ldots, c_m)$. Thus $\delta \in \Omega_{F, c}$. On each $\mathscr B(G_i, F)$, the automorphism $g \delta$ induces $a_i$, hence $g \delta$ and $a$ agree in $\mathrm{Aut}(\mathscr B(G, F))$. Since the action on the building is faithful, we have $a = g \delta$ geometrically. This proves surjectivity.

For injectivity, suppose that $(g, \delta)$ acts trivially on $(\overline X, D)$, hence also trivially on $\mathscr B(G, F)$. For each $\phi$-orbit $I \subseteq \Delta$, the subgroup
$P_{\Delta \setminus I}$ is a maximal proper rational parabolic subgroup of $G$. Thus
\begin{equation*}
    P_{\Delta \setminus I} = g \delta(P_{\Delta \setminus I}) g^{-1} = g P_{\Delta \setminus \delta(I)} g^{-1}.
\end{equation*}
The LHS has type $\Delta \setminus I$ while the RHS has type $\Delta \setminus \delta(I)$. It follows that $\delta(I) = I$ for every $\phi$-orbit in $\Delta$. Since $\delta$ also preserves $\mathrm{Supp}(c)$, which meets each such orbit in a singleton, and since $\delta$ commutes with $\phi$, we deduce that $\delta$ fixes each orbit pointwise. Thus $\delta = 1$ and $g$ acts trivially on $\mathscr B(G, F)$. It follows that $g = 1$ by \cite{tits_buildings_1974} Corollary 5.5. Indeed $G$ is adjoint and has no anisotropic normal factor over $\mathbb F_q$, since each of the $F$-simple factors $G_i$ has positive relative semisimple rank.
\end{proof}

\begin{proof}[Proof of Theorem \ref{thm:main}]
Let $K/k_0$ be a field extension. The base change isomorphisms of Theorem \ref{thm:building-descent} fit into the commutative diagram
\begin{equation*}
    \begin{tikzcd}[column sep=large]
        & G_{\mathrm{ad}}^F \rtimes \Omega_{F, c} \arrow[dl] \arrow[d] \arrow[dr] & \\
        \mathrm{Aut}_k(X) & \mathrm{Aut}_{k_0}(X_0) \arrow[l, "\sim"'] \arrow[r, "\sim"] & \mathrm{Aut}_K(X_{0, K}).
    \end{tikzcd}
\end{equation*}
The three arrows pointing downward are induced by the action defined over $k_0$ in Subsection \ref{subsec:natural-actions}. Thus to prove that the composition in \eqref{eq:natural-actions} is an isomorphism over $K$, it is enough to do so over $k$. But over $k$, the first arrow is an isomorphism by Proposition \ref{prop:pair-automorphisms}. The second arrow is an isomorphism over every extension of $k_0$ by Theorem \ref{thm:building-descent}. It follows that both arrows are isomorphisms over $K$.
\end{proof}

\section{Classification of the groups \texorpdfstring{$\Omega_{F,c}$}{Omega(F,c)}}\label{sec:diagram-groups}

For a fixed pair $(G, F)$, the group $\Omega_{F, c}$ appearing in Theorem \ref{thm:main} may vary with $c$, even among Coxeter elements with the same support. In this section we determine the possible groups $\Omega_{F, c}$ and explain how to compute them for a given $c$. The computation of $\Omega_{F, c}$ in this section is valid in arbitrary characteristic.

We use the correspondence between Coxeter elements and acyclic orientations described by Shi in \cite{shi_enumeration_1997} Section 1. Recall that, in the usual sense, a Coxeter element of a Coxeter system $(W, S)$ is a product of the elements of $S$, each occurring exactly once. Thus our Coxeter element $c$ for $(G, F)$ is a Coxeter element in this sense for the Coxeter system $(W_{\mathrm{Supp}(c)}, \mathrm{Supp}(c))$, where $W_{\mathrm{Supp}(c)}$ denotes the standard parabolic subgroup of $W$ generated by $\mathrm{Supp}(c)$. We draw a graph with vertex set $\mathrm{Supp}(c)$, joining two distinct vertices by a single edge if the corresponding reflections do not commute. For $c = s_1 \cdots s_r$, we orient each such edge from $s_i$ to $s_j$ if $i < j$.

By \cite{shi_enumeration_1997} Proposition 1.3, two products in which each element of $\mathrm{Supp}(c)$ occurs exactly once are equal if and only if they give the same orientation. Moreover, the graph is a forest, so every orientation is acyclic and hence arises from such a product by \cite{shi_enumeration_1997} Theorem 1.5. We deduce from \eqref{eq:omega-definition} that
\begin{equation}\label{eq:omega-orientation}
    \Omega_{F, c} = \left\{ \delta \in \mathrm{Aut}(\Delta) \ \middle|\ \begin{array}{l}
        \delta \phi = \phi \delta, \quad \delta(\mathrm{Supp}(c)) = \mathrm{Supp}(c),\\
        \delta \text{ preserves the orientation defined by } c
    \end{array}\right\}.
\end{equation}
We stress the fact that elements $\delta \in \mathrm{Aut}(\Delta)$ are also required to preserve the Cartan matrix.

For instance, suppose that $F$ is split and consider the cases of types $A_3$ and $B_3$. We index the simple reflections consecutively along the Dynkin diagram, doing so that $s_3$ corresponds to the short simple root in type $B_3$. We then consider the two Coxeter elements $c_1 = s_1s_2s_3$ and $c_2 = s_1s_3s_2$ and their associated oriented graphs, which agree in both cases of type $A_3$ and $B_3$.
\begin{equation*}
    \begin{array}{c|cc}
        \text{Type} & A_3 & B_3\\[3pt]
        \text{Dynkin diagram}
        & s_1 - s_2 - s_3
        & s_1 - s_2 \Rightarrow s_3\\[3pt]
        \hline
        c_1 = s_1s_2s_3
        & s_1 \longrightarrow s_2 \longrightarrow s_3
        & s_1 \longrightarrow s_2 \longrightarrow s_3\\
        \Omega_{F, c_1} & 1 & 1\\[3pt]
        \hline
        c_2 = s_1s_3s_2
        & s_1 \longrightarrow s_2 \longleftarrow s_3
        & s_1 \longrightarrow s_2 \longleftarrow s_3\\
        \Omega_{F, c_2} & \mathbb Z/2\mathbb Z & 1
    \end{array}
\end{equation*}
In both cases, the permutation exchanging $s_1$ and $s_3$ preserves the orientation associated with $c_2$, and fails to preserve it for $c_1$. However, this permutation preserves the Cartan matrix only in type $A_3$.

In particular, for $G = \mathrm{PGL}_4$ and every $q$, Theorem \ref{thm:main} gives
\begin{equation*}
    \begin{aligned}
        \mathrm{Aut}_k(X_G(c_1)) & \simeq \mathrm{PGL}_4(\mathbb F_q),\\
        \mathrm{Aut}_k(X_G(c_2)) & \simeq \mathrm{PGL}_4(\mathbb F_q)
        \rtimes \mathbb Z/2\mathbb Z.
    \end{aligned}
\end{equation*}
Going through the constructions of Subsection \ref{subsec:natural-actions}, for the standard pinning of $\mathrm{PGL}_4$ given by $x_{\alpha_i}(u) = [I_4 + uE_{i, i+1}]$, where $E_{i, j}$ denotes the square matrix with $1$ in position $(i, j)$ and $0$ everywhere else, the nontrivial element of $\mathbb Z/2\mathbb Z$ acts on $\mathrm{PGL}_4(\mathbb F_q)$ by
\begin{equation*}
    [g] \longmapsto [Jg^{-T}J^{-1}], \qquad J \coloneq \begin{pmatrix}
        0 & 0 & 0 & 1\\
        0 & 0 & -1 & 0\\
        0 & 1 & 0 & 0\\
        -1 & 0 & 0 & 0
    \end{pmatrix}.
\end{equation*}
Indeed, for each $1 \leq i \leq 3$ we have $JE_{i+1, i}J^{-1} = -E_{4-i, 5-i}$ so this automorphism sends $x_{\alpha_i}(u)$ to $x_{\alpha_{4-i}}(u)$ and is therefore the pinned lift of the diagram automorphism exchanging $s_1$ and $s_3$.

\subsection{The \texorpdfstring{$F$}{F}-simple case}

Passing from $G$ to $G_{\mathrm{ad}}$ leaves $\Omega_{F, c}$ unchanged so we may assume that $G$ is adjoint. Suppose first that $G$ is $F$-simple. We use the notation of Subsection \ref{subsec:f-simple-case} and write
\begin{equation*}
    G = H_0 \times \cdots \times H_{b-1}, \qquad F(H_j) = H_{j+1},
\end{equation*}
where the $H_j$ are the simple factors of $G$ and the indices are taken modulo $b$. Recall that $\Delta_0$ denotes the set of simple reflections of $H_0$ and that $\sigma = (\phi^b)_{|H_0}$. Thus $F^b_{|H_0} = (F_q^b)_{|H_0} \circ \sigma$. In the first column of Table \ref{tab:diagram-groups}, the left superscript indicates the order of $\sigma$ and is omitted when $\sigma = 1$.

\begin{proposition}
    For each type of $(H_0, F^b)$ and each number $b$ of simple factors of $G$, the groups $\Omega_{F, c}$ obtained as $c$ ranges over the Coxeter elements for $(G, F)$ are, up to isomorphism, precisely those listed in Table \ref{tab:diagram-groups}.
\end{proposition}

In particular, $\Omega_{F, c}$ is trivial whenever $G$ is $F$-simple and $\sigma \not = 1$.

\begin{table}[htbp]
    \centering
    \begin{tabular}{lll}
        \hline
        Type of $(H_0, F^b)$ & Number $b$ of factors & Possible $\Omega_{F, c}$\\
        \hline
        $A_1$ & arbitrary & $1$\\
        $A_{2m}$, $m \geq 1$ & odd & $1$\\
        $A_{2m}$, $m \geq 1$ & even & $1,\ \mathbb Z/2\mathbb Z$\\
        $A_{2m+1}$, $m \geq 1$ & arbitrary & $1,\ \mathbb Z/2\mathbb Z$\\
        $B_{\ell},\ C_{\ell}$, $\ell \geq 2$ & arbitrary & $1$\\
        $D_4$ & $1$ & $\mathbb Z/2\mathbb Z,\ \mathfrak S_3$\\
        $D_4$ & $b \geq 2$ & $1,\ \mathbb Z/2\mathbb Z,\ \mathfrak S_3$\\
        $D_{\ell}$, $\ell \geq 5$ & arbitrary & $1,\ \mathbb Z/2\mathbb Z$\\
        $E_6$ & arbitrary & $1,\ \mathbb Z/2\mathbb Z$\\
        $E_7,\ E_8,\ F_4,\ G_2$ & arbitrary & $1$\\
        ${}^2 A_{\ell}$, $\ell \geq 2$ & arbitrary & $1$\\
        ${}^2 D_{\ell}$, $\ell \geq 4$ & arbitrary & $1$\\
        ${}^3 D_4,\ {}^2 E_6$ & arbitrary & $1$\\
        \hline
    \end{tabular}
    \caption{The groups $\Omega_{F, c}$ for $G$ adjoint and $F$-simple.}
    \label{tab:diagram-groups}
\end{table}

\begin{proof}
Let $\delta \in \mathrm{Aut}(\Delta)$ commute with $\phi$ and write $\delta$ as well for its pinned lift. Since $\delta$ permutes the connected components of the absolute Dynkin diagram, there is a unique $0 \leq t < b$ such that $\delta(H_0) = H_t$. Then $\phi^{-t}\delta$ preserves $H_0$ and its restriction to $\Delta_0$ commutes with $\sigma$.

Suppose first that $\sigma \neq 1$. As in the proof of Proposition \ref{prop:building-automorphisms}, we have
\begin{equation*}
    C_{\mathrm{Aut}(\Delta_0)}(\sigma) = \langle \sigma \rangle.
\end{equation*}
Thus $\phi^{-t}\delta$ agrees with $\sigma^j$ on $\Delta_0$ for some integer $j$. Since $\delta$ commutes with $\phi$ and every $\phi$-orbit in $\Delta$ meets $\Delta_0$, we deduce that $\delta = \phi^{t+bj}$ on $\Delta$. In particular, $\delta$ stabilizes every $\phi$-orbit. If $\delta(c) = c$ it therefore fixes the unique element of $\mathrm{Supp}(c)$ in each orbit, and it follows that $\delta = 1$.

Suppose now that $\sigma = 1$. Each $\phi$-orbit in $\Delta$ has cardinality $b$ and meets $\Delta_0$ in precisely one simple reflection. For each $s \in \Delta_0$, let $h(s) \in \mathbb Z/b\mathbb Z$ be determined by the condition $\phi^{h(s)}(s) \in \mathrm{Supp}(c)$. 

Let $\gamma$ be the restriction of $\phi^{-t} \delta$ to $\Delta_0$. We have
\begin{equation*}
    \forall s \in \Delta_0, \forall j \in \mathbb Z/b\mathbb Z, \qquad \delta(\phi^j(s)) = \phi^{j+t}(\gamma(s)).
\end{equation*}
Conversely, for every $\gamma \in \mathrm{Aut}(\Delta_0)$ and $t \in \mathbb Z/b\mathbb Z$, this formula defines a diagram automorphism commuting with $\phi$. We thus have an isomorphism of groups
\begin{equation*}
    C_{\mathrm{Aut}(\Delta)}(\phi) \xrightarrow{\sim} \mathrm{Aut}(\Delta_0) \times \mathbb Z/b\mathbb Z, \qquad \delta \longmapsto (\gamma, t).
\end{equation*}
Under this identification, we regard $\Omega_{F, c}$ as a subgroup of $\mathrm{Aut}(\Delta_0) \times \mathbb Z/b\mathbb Z$. A pair $(\gamma, t)$ preserves $\mathrm{Supp}(c)$ if and only if
\begin{equation}\label{eq:support-condition}
    \forall s \in \Delta_0, \qquad h(\gamma(s)) = h(s) + t.
\end{equation}
Via the bijection $\Delta_0 \xrightarrow{\sim} \mathrm{Supp}(c)$ given by $s \mapsto \phi^{h(s)}(s)$, we may regard the oriented graph associated with $c$ as a graph with vertex set $\Delta_0$. In this graph, two distinct vertices $s, s' \in \Delta_0$ are joined by an edge if and only if they are adjacent in the Dynkin diagram of $H_0$ and $h(s) = h(s')$. Indeed, if $h(s) \not = h(s')$ then the corresponding simple reflections belong to distinct simple factors of $G$ and hence commute. Thus starting from the Dynkin diagram of $H_0$, we delete the edges joining vertices with different values of $h$ and orient the remaining edges according to the order of the corresponding reflections in $c$. By \eqref{eq:omega-orientation}, a pair $(\gamma, t)$ satisfying \eqref{eq:support-condition} belongs to $\Omega_{F, c}$ if and only if $\gamma$ preserves this orientation. The homomorphism
\begin{equation*}
    \Omega_{F, c} \longrightarrow \mathrm{Aut}(\Delta_0), \qquad (\gamma, t) \longmapsto \gamma
\end{equation*}
is injective, since $\gamma = 1$ implies $t = 0$ by \eqref{eq:support-condition}. Thus $\mathrm{Aut}(\Delta_0)$ being trivial implies that $\Omega_{F, c}$ is trivial as well. We treat the remaining cases successively.

In types $A_{2m+1}$ with $m \geq 1$, $D_{\ell}$ with $\ell \geq 5$ and $E_6$, the unique nontrivial diagram automorphism $\gamma$ fixes a vertex. Applying \eqref{eq:support-condition} to this vertex gives $t = 0$. The trivial group and $\mathbb Z/2\mathbb Z$ both occur when $\mathrm{Supp}(c) = \Delta_0$. Indeed, if we just orient every edge towards a fixed vertex of $\gamma$, we get an orientation preserved by $\gamma$. Reversing just one edge which is moved by $\gamma$ gives an orientation which is no longer preserved by $\gamma$. Thus $\Omega_{F, c}$ can be trivial or $\mathbb Z/2\mathbb Z$.

In type $A_{2m}$ we index the vertices of $\Delta_0$ consecutively by $u_1, \ldots, u_{2m}$ and we let $\gamma$ be the unique nontrivial diagram automorphism. Applying \eqref{eq:support-condition} twice gives $2t = 0$ in $\mathbb Z/b\mathbb Z$. If $t = 0$, then $h(u_m) = h(u_{m+1})$ since $\gamma$ exchanges $u_m$ and $u_{m+1}$. The edge between them is therefore present in the graph, and therefore no orientation is preserved by $\gamma$. Hence $\Omega_{F, c}$ can be nontrivial only if $b$ is even and $t = b/2 > 0$.

For even $b$, we take
\begin{equation*}
    c = (u_1 \cdots u_m)\phi^{b/2}(u_{2m} \cdots u_{m+1}).
\end{equation*}
The automorphism corresponding to $(\gamma, b/2)$ exchanges the two products, which commute since they belong to different simple factors. Thus it fixes $c$ and therefore $\Omega_{F, c} \simeq \mathbb Z/2\mathbb Z$. For any $b$, taking $\mathrm{Supp}(c) = \Delta_0$ forces $t = 0$ and gives $\Omega_{F, c} = 1$.

For instance, in type $A_4$ with $b = 2$, these two choices give
\begin{equation*}
    \begin{array}{ccc}
        c & \text{Oriented graph on } \Delta_0 & \Omega_{F,c}\\[2pt]
        \hline
        u_1u_2u_3u_4 & u_1 \longrightarrow u_2 \longrightarrow u_3 \longrightarrow u_4 & 1\\
        u_1u_2\,\phi(u_4u_3) & u_1 \longrightarrow u_2 \qquad u_3 \longleftarrow u_4 & \mathbb Z/2\mathbb Z
    \end{array}
\end{equation*}
In the second row, the middle edge disappears because $u_2$ and $\phi(u_3)$ belong to different factors. Thus $\gamma$ exchanges the two remaining edges and preserves their orientations.

It remains to consider type $D_4$. We write $v$ for the central vertex of $\Delta_0$ and $x, y, z$ for the other three vertices. Since every diagram automorphism fixes $v$, we again have $t = 0$. Recall that an outer vertex $s \in \{x, y, z\}$ is joined to $v$ in the oriented graph associated with $c$ if and only if $h(s) = h(v)$. Since $t = 0$, it follows from \eqref{eq:support-condition} and \eqref{eq:omega-orientation} that $\Omega_{F, c}$ consists of the permutations of $\{x, y, z\}$ preserving both the values of $h$ and the orientation of the edges incident to $v$.

If $b = 1$ then $h$ is identically zero, so only the orientations of the three edges matter. Thus $\Omega_{F, c} \simeq \mathfrak S_3$ if all three edges point towards $v$ or all three point away from $v$, and $\Omega_{F,c} \simeq \mathbb Z/2\mathbb Z$ otherwise. For $b \geq 2$ both possibilities still occur by taking $\mathrm{Supp}(c) = \Delta_0$, and we can also obtain the trivial group. The following examples illustrate the three cases.
\begin{equation*}
    \begin{array}{ccc}
        c = xyzv & c = xzvy & c = xvy\,\phi(z)\\[4pt]
        \begin{tikzpicture}
            \node (x) at (-1,0) {$x$};
            \node (v) at (0,0) {$v$};
            \node (y) at (1,0) {$y$};
            \node (z) at (0,0.8) {$z$};
            \draw[->] (x) -- (v);
            \draw[->] (y) -- (v);
            \draw[->] (z) -- (v);
        \end{tikzpicture}
        &
        \begin{tikzpicture}
            \node (x) at (-1,0) {$x$};
            \node (v) at (0,0) {$v$};
            \node (y) at (1,0) {$y$};
            \node (z) at (0,0.8) {$z$};
            \draw[->] (x) -- (v);
            \draw[->] (v) -- (y);
            \draw[->] (z) -- (v);
        \end{tikzpicture}
        &
        \begin{tikzpicture}
            \node (x) at (-1,0) {$x$};
            \node (v) at (0,0) {$v$};
            \node (y) at (1,0) {$y$};
            \node (z) at (0,0.8) {$z$};
            \draw[->] (x) -- (v);
            \draw[->] (v) -- (y);
        \end{tikzpicture}
        \\[2pt]
        \Omega_{F,c} \simeq \mathfrak S_3 &
        \Omega_{F,c} \simeq \mathbb Z/2\mathbb Z &
        \Omega_{F,c} = 1
    \end{array}
\end{equation*}
In the third example, $h(z) = 1$ and $h(x) = h(y) = h(v) = 0$. Thus $z$ is isolated and the two arrows distinguish $x$ from $y$.
\end{proof}

Let us make the action of $\Omega_{F, c}$ on $G^F$ explicit in type $A_2$ with $b = 2$ and $\sigma = 1$. Take
\begin{equation*}
    G = \mathrm{PGL}_3 \times \mathrm{PGL}_3, \qquad F(x, y) = (F_q(y), F_q(x)).
\end{equation*}
Let $s_1, s_2$ be the simple reflections of $\mathrm{PGL}_3$ and let $\eta$ be the pinned automorphism exchanging them. For $c = (s_1,1) (1,s_2)$, the two simple reflections occurring in $c$ belong to different factors. The group $\Omega_{F,c}$ has order two and is generated by
\begin{equation*}
    \delta : G \longrightarrow G, \qquad (x, y) \longmapsto (\eta(y), \eta(x)).
\end{equation*}
The projection $(x, y) \mapsto x$ identifies $G^F$ with $\mathrm{PGL}_3(\mathbb F_{q^2})$. Since $\delta(x, F_q(x)) = (\eta(F_q(x)), \eta(x))$, the action of $\delta$ on this group is given by $x \mapsto \eta(F_q(x))$. Thus for every field extension $K/\mathbb F_{q^2}$, Theorem \ref{thm:main} gives
\begin{equation*}
    \mathrm{Aut}_K(X_{0, K}) \simeq \mathrm{PGL}_3(\mathbb F_{q^2}) \rtimes \mathbb Z/2\mathbb Z
\end{equation*}
with the action just described.

\subsection{The general case}

We now let $G$ be an arbitrary connected reductive group. If $G$ is a torus then $\Omega_{F, c} = 1$. Otherwise, as in Subsection \ref{subsec:products} we write $G_{\mathrm{ad}} = G_1 \times \cdots \times G_m$ as a product of $F$-simple factors. For each $i$ let $\Delta_i \subseteq \Delta$ denote the set of simple reflections of $G_i$ and write $F_i = F_{|G_i}$ and $\phi_i = \phi_{|\Delta_i}$. Let $c_i$ be the projection of $c$ to the Weyl group of $G_i$.

We say that two indices $i$ and $j$ are equivalent if there is an isomorphism $\theta : \Delta_i \xrightarrow{\sim} \Delta_j$ of the absolute Dynkin diagrams such that
\begin{equation*}
    \theta \phi_i = \phi_j \theta \quad \text{and} \quad \theta(c_i) = c_j.
\end{equation*}
Equivalently, we may replace the second condition by requiring that $\theta$ carry $\mathrm{Supp}(c_i)$ onto $\mathrm{Supp}(c_j)$ and preserve the orientations defined by $c_i$ and $c_j$.

\begin{corollary}
    Let $i_1, \ldots, i_u$ be representatives of the equivalence classes of indices and let $n_j \geq 1$ be the cardinality of the class of $i_j$. There is an isomorphism
    \begin{equation*}
        \Omega_{F, c} \simeq \prod_{j = 1}^u \left( \Omega_{F_{i_j}, c_{i_j}}^{n_j} \rtimes \mathfrak S_{n_j} \right),
    \end{equation*}
    where $\mathfrak S_{n_j}$ acts by permuting the $n_j$ copies of $\Omega_{F_{i_j}, c_{i_j}}$.
\end{corollary}

\begin{proof}
Let $\delta \in \Omega_{F, c}$. Recall that each $\Delta_i$ is the union of the connected components of $\Delta$ belonging to a single $\phi$-orbit. Since $\delta$ commutes with $\phi$, it permutes the $\Delta_i$'s. If $\delta(\Delta_i) = \Delta_j$ then projecting the equality $\delta(c) = c$ to the Weyl group of $G_j$ gives $\delta(c_i) = c_j$. Thus $i$ and $j$ are equivalent.

Conversely, fix $j$ and for each $i$ in the class of $i_j$ choose an isomorphism $\theta_i : \Delta_i \xrightarrow{\sim} \Delta_{i_j}$ as in the definition of the equivalence relation. A permutation $\sigma$ of the indices in this class acts on the corresponding diagrams by
\begin{equation*}
    \forall s \in \Delta_i, \qquad s \longmapsto \theta_{\sigma(i)}^{-1}(\theta_i(s)) \in \Delta_{\sigma(i)}.
\end{equation*}
We extend this action by the identity on the other diagrams to get an embedding $\mathfrak S_{n_j} \hookrightarrow \Omega_{F, c}$. Within this class, the automorphisms preserving each factor separately form a group isomorphic to $\Omega_{F_{i_j}, c_{i_j}}^{n_j}$ on which $\mathfrak S_{n_j}$ acts by permuting the copies. Since the choices for distinct classes are independent, this gives the desired isomorphism.
\end{proof}

For instance if $G = (\mathrm{PGL}_2)^m$ and $F$ is split, all the factors are equivalent and $\Omega_{F_i,c_i} = 1$ for each $i$. Thus $\Omega_{F,c} \simeq \mathfrak S_m$.

Finally, let $G = \mathrm{PGL}_4 \times \mathrm{PGL}_4$ with $F$ split. Consider again the Coxeter elements $c_1 = s_1s_2s_3$ and $c_2 = s_1s_3s_2$ of type $A_3$ from the beginning of this section. Let $\gamma$ be the diagram automorphism exchanging $s_1$ and $s_3$. We have $\gamma(c_1) = c_1^{-1}$ and $\gamma(c_2) = c_2$. We obtain
\begin{equation*}
    \begin{array}{c@{\quad}c@{\quad}c@{\quad}c}
        c & \text{First factor} & \text{Second factor} & \Omega_{F,c}\\[2pt]
        \hline
        (c_1, c_2) & s_1 \to s_2 \to s_3 & s_1 \to s_2 \leftarrow s_3 & \mathbb Z/2\mathbb Z\\
        (c_1, c_1^{-1}) & s_1 \to s_2 \to s_3 & s_1 \leftarrow s_2 \leftarrow s_3 & \mathbb Z/2\mathbb Z\\
        (c_2, c_2) & s_1 \to s_2 \leftarrow s_3 & s_1 \to s_2 \leftarrow s_3 & (\mathbb Z/2\mathbb Z)^2 \rtimes \mathfrak S_2
    \end{array}
\end{equation*}
In the first row the factors are not equivalent since no diagram automorphism carries $c_1$ to $c_2$. In the second row they are equivalent via $\gamma$. Thus the nontrivial element of $\Omega_{F, c}$ in each of the first two rows acts on the Weyl group of $G$ by
\begin{equation*}
    (x, y) \longmapsto (x, \gamma(y)) \qquad \text{and} \qquad (x, y) \longmapsto (\gamma(y), \gamma(x)),
\end{equation*}
respectively.

\section{A counterexample for \texorpdfstring{$\mathrm{Sp}_4$}{Sp4} over \texorpdfstring{$\mathbb F_2$}{F2}}\label{sec:c2-counterexample}

In this last section we take $G = \mathrm{Sp}_4$ and let $F$ be the Frobenius morphism of the split $\mathbb F_2$-structure on $G$. We index the simple roots so that $\alpha_1$ is short and $\alpha_2$ is long, and we write $s_i \coloneq s_{\alpha_i}$. The Dynkin diagram of type $C_2$ has no nontrivial automorphism, so $\Omega_{F, c} = 1$ for both Coxeter elements. Moreover, since $Z(G)(k) = 1$ the quotient map $G \to G_{\mathrm{ad}}$ is bijective on $k$-points and induces an isomorphism $G^F \xrightarrow{\sim} G_{\mathrm{ad}}^F$. Recall also that $G^F = \mathrm{Sp}_4(\mathbb F_2) \simeq \mathfrak S_6$.

Here $q = 2$ and the absolute Dynkin diagram of $G$ has a double edge. We show that the conclusion of Theorem \ref{thm:main} holds for $s_1s_2$ and fails for $s_2s_1$. For each of these two Coxeter elements $c$, we denote by $X_0(c)$ the $\mathbb F_2$-model of $X_G(c)$ defined in Subsection \ref{subsec:compactification} and we write $X_{0, K}(c) \coloneq X_0(c) \otimes_{\mathbb F_2} K$.

\begin{proposition}
    For every field extension $K/\mathbb F_2$ we have
    \begin{equation*}
        \begin{aligned}
            \mathrm{Aut}_K(X_{0, K}(s_1s_2)) &\simeq \mathfrak S_6,\\
            \mathrm{Aut}_K(X_{0, K}(s_2s_1)) &\simeq \mathrm{Aut}(\mathfrak S_6).
        \end{aligned}
    \end{equation*}
    Under these isomorphisms the image of $\mathrm{Sp}_4(\mathbb F_2)$ is the whole group in the first case and the subgroup of inner automorphisms in the second.
\end{proposition}

\begin{proof}
For each of these two Coxeter elements $c$, we write $D(c) \coloneq \overline X_G(c) \setminus X_G(c)$ for the boundary. Since $k_0 = \mathbb F_2$, by Theorem \ref{thm:building-descent} it is enough to compute $\mathrm{Aut}_k(\overline X_G(c), D(c))$. By the same theorem, we may identify this group with its image in $\mathrm{Aut}(\mathscr B(G, F))$ under \eqref{eq:building-action}.

Let $V_0 \coloneq \mathbb F_2^4$ be equipped with the symplectic form $(\cdot, \cdot)$ whose matrix in the standard basis $e_1, \ldots, e_4$ has one on the antidiagonal and zero everywhere else, and put $V \coloneq V_0 \otimes_{\mathbb F_2} k$. The flag variety $\mathcal B(G)$ parametrizes pairs $(L, U)$ consisting of a line $L$ contained in a Lagrangian plane $U$ in $V$. We take $T$ to be the diagonal torus and $B$ to be the stabilizer of the flag $(L_0, U_0)$ given by
\begin{equation*}
    L_0 \coloneq k e_1, \qquad U_0 \coloneq k e_1 + k e_2.
\end{equation*}
The simple reflection $s_1$ changes the line and $s_2$ changes the plane. Thus we get the following descriptions 
\begin{equation}\label{eq:c2-surfaces}
    \begin{aligned}
        \overline X_G(s_1s_2) &= \{(L, U) \in \mathcal B(G) \mid F(L) \subseteq U\},\\
        \overline X_G(s_2s_1) &= \{(L, U) \in \mathcal B(G) \mid L \subseteq F(U)\}.
    \end{aligned}
\end{equation}
For the second surface, see also \cite{gortz_deligne-lusztig_2026} Section 6.2 and Proposition 6.2.

In both cases a flag belongs to $D(c)$ if and only if $F(L) = L$ or $F(U) = U$. In particular $D(s_1s_2)$ and $D(s_2s_1)$ have the same irreducible components which we now describe. For a line or a Lagrangian plane $W$ in $V$, write $P(W)$ for its stabilizer in $G$. All the maximal proper rational parabolic subgroups of $G$ have the form $P(W)$. In particular we have
\begin{equation*}
    P(U_0) = P_{\{s_1\}}, \qquad P(L_0) = P_{\{s_2\}}.
\end{equation*}
Thus the rational parabolic subgroups of type $\{s_1\}$ are the $P(U)$ for $U$ a rational Lagrangian plane, and those of type $\{s_2\}$ are the $P(L)$ for $L$ a rational line. In the notation of Subsection \ref{subsec:compactification}, the corresponding irreducible components of $D(c)$ are
\begin{equation*}
    \begin{aligned}
        \overline{C_{P(U)}} &= \{(L', U') \in \mathcal B(G) \mid U' = U\},\\
        \overline{C_{P(L)}} &= \{(L', U') \in \mathcal B(G) \mid L' = L\}.
    \end{aligned}
\end{equation*}
These two curves meet if and only if $L \subseteq U$ in which case their intersection is the point $C_{P(L) \cap P(U)}$ by \eqref{eq:boundary-intersection}.

We may therefore view $\mathscr B(G, F)$ as the incidence graph of the lines and Lagrangian planes in $V_0$. In other words, the vertices of $\mathscr B(G, F)$ are these lines and Lagrangian planes, and the edges connect a line $L$ and a plane $U$ whenever $L \subset U$. We claim that the automorphisms of this graph sending lines to lines and planes to planes are precisely those induced by $G^F$. Indeed each line in $V_0$ contains a unique nonzero vector. Thus such an automorphism induces a permutation $h$ of $V_0 \setminus \{0\}$, which we extend by setting $h(0) = 0$. Two distinct lines lie in a common Lagrangian plane if and only if they are orthogonal. Since the form takes values in $\mathbb F_2$ we deduce that
\begin{equation*}
    \forall v, w \in V_0, \qquad (h(v), h(w)) = (v, w).
\end{equation*}
In particular, for all $v, w, z \in V_0$ we have
\begin{equation*}
    (h(v+w) - h(v) - h(w), h(z)) = 0.
\end{equation*}
Since $h$ is surjective and the form $(\cdot, \cdot)$ is non degenerate, it follows that $h$ is additive and hence $\mathbb F_2$-linear. Thus $h \in G^F$ as desired.

As the graph $\mathscr B(G, F)$ is connected and bipartite, every automorphism either preserves the lines and the Lagrangian planes, or they exchange them. To decide whether an automorphism of $(\overline X_G(c), D(c))$ can exchange them, we first compare the self-intersection numbers of the curves $\overline{C_{P(U)}}$ and $\overline{C_{P(L)}}$. Since $F$ is split, by \eqref{eq:degree-cocharacter} we have $\nu_{\alpha_i} = \alpha_i^{\vee}$ and $F_* \nu_{\alpha_i} = 2\alpha_i^{\vee}$ for $i = 1, 2$. Besides we have
\begin{equation*}
    \langle \alpha_2, \alpha_1^{\vee} \rangle = -2, \qquad
    \langle \alpha_1, \alpha_2^{\vee} \rangle = -1.
\end{equation*}
By Proposition \ref{prop:normal-degrees} we obtain
\begin{equation*}
    \begin{array}{c|cc}
        c & \deg N_{\overline{C_{P(U)}} / \overline X_G(c)}
          & \deg N_{\overline{C_{P(L)}} / \overline X_G(c)}\\[3pt]
        \hline
        s_1s_2 & -4 & -1\\
        s_2s_1 & -2 & -2
    \end{array}
\end{equation*}
In particular, every automorphism of $(\overline X_G(s_1s_2), D(s_1s_2))$ preserves the lines and the Lagrangian planes, while they might be exchanged for automorphisms of $(\overline X_G(s_2s_1), D(s_2s_1))$. We deduce that
\begin{equation*}
    \begin{aligned}
        \mathrm{Aut}_k(\overline X_G(s_1s_2), D(s_1s_2)) &= G^F,\\
        [\mathrm{Aut}_k(\overline X_G(s_2s_1), D(s_2s_1)) : G^F] &\leq 2.
    \end{aligned}
\end{equation*}

\begin{remark}
    The second row of the table illustrates why the hypothesis on $q$ in Theorem \ref{thm:main} is relevant. Indeed, for $c = s_2s_1$ the two degrees are given respectively by
    \begin{equation*}
        \langle \alpha_2, \alpha_1^{\vee} \rangle = -2 \qquad \text{and} \qquad q \langle \alpha_1, \alpha_2^{\vee} \rangle = -2.
    \end{equation*}
    Since $q = 2$ divides $\langle \alpha_2, \alpha_1^{\vee} \rangle$, we can no longer recover the exponent $j$ in \eqref{eq:cartan-from-degree} from the degree alone, and hence neither can we guarantee that the bijection $\vartheta_a$ preserves the Cartan matrix.
\end{remark}

We now construct an involution of $\overline X_G(s_2s_1)$ exchanging the lines and the Lagrangian planes. By \eqref{eq:c2-surfaces} the two conditions on the flag $(L, U)$ are $L \subseteq U$ and $L \subseteq F(U)$. We will replace $U$ by a second line $M$ in such a way that interchanging $L$ and $M$ exchanges these two conditions.

For this purpose we use the correspondence between lines and Lagrangian planes described by Tits in \cite{SB_1960-1961__6__65_0} Paragraph 4.1. We describe this correspondence using the matrix formula of Görtz and Schröer for the exceptional isogeny $\tau : G \to G$ defined in \cite{gortz_deligne-lusztig_2026} Equation (8.19). By \cite{gortz_deligne-lusztig_2026} Proposition 8.9, $\tau$ is defined over $\mathbb F_2$, it satisfies $\tau^2 = F$ and it exchanges the two simple reflections. As it preserves $B$, it exchanges $P_{\{s_1\}}$ and $P_{\{s_2\}}$ and thus induces morphisms
\begin{equation*}
    \begin{aligned}
        \lambda : G/P_{\{s_1\}} &\longrightarrow G/P_{\{s_2\}}, & gU_0 &\longmapsto \tau(g)L_0,\\
        \mu : G/P_{\{s_2\}} &\longrightarrow G/P_{\{s_1\}}, & gL_0 &\longmapsto \tau(g)U_0.
    \end{aligned}
\end{equation*}
Thus $\lambda$ sends a Lagrangian plane to a line and $\mu$ sends a line to a Lagrangian plane. Since $\tau^2 = F$, we have
\begin{equation}\label{eq:c2-compositions}
    \mu(\lambda(U)) = F(U), \qquad \lambda(\mu(L)) = F(L).
\end{equation}
If $L \subseteq U$ we may write $(L, U) = (gL_0, gU_0)$ for some $g \in G$, so that $\lambda(U) = \tau(g)L_0 \subseteq \tau(g)U_0 = \mu(L)$. Applying this implication twice gives
\begin{equation*}
    L \subseteq U \quad \implies \quad \lambda(U) \subseteq \mu(L) \quad \implies \quad F(L) \subseteq F(U).
\end{equation*}
Since the last condition is equivalent to the first, upon setting $M \coloneq \lambda(U)$ we obtain
\begin{equation*}
    \begin{aligned}
        L \subseteq U    &\quad \iff \quad M \subseteq \mu(L),\\
        L \subseteq F(U) &\quad \iff \quad L \subseteq \mu(M).
    \end{aligned}
\end{equation*}
The two conditions on the right are exchanged by $(L, M) \mapsto (M, L)$.

We now check that we can recover the plane $U$ from the two lines $L$ and $M$ by an algebraic morphism. More precisely, writing $\mathbb P(V)$ for the variety of lines in $V$, we claim that the morphism
\begin{equation}\label{eq:c2-flags}
    \begin{aligned}
        \mathcal B(G) &\longrightarrow \{(L, M) \in \mathbb P(V) \times \mathbb P(V) \mid M \subseteq \mu(L)\},\\
        (L, U) &\longmapsto (L, \lambda(U))
    \end{aligned}
\end{equation}
is an isomorphism. By \eqref{eq:c2-compositions} $\lambda$ is bijective on $k$-points. The first equivalence above thus shows that for each pair $(L, M)$ on the right-hand side of \eqref{eq:c2-flags}, there is a unique Lagrangian plane $U$ containing $L$ such that $\lambda(U) = M$. We give explicit formulas for its Plücker coordinates.

Let us write $U = gU_0$ so that the first two columns of $g$ form a basis of $U$. For $1 \leq i < j \leq 4$, we denote by $p_{ij}$ the minor of $g$ with rows $i, j$ and columns $1, 2$. By reading the first column of $\tau(g)$ in \cite{gortz_deligne-lusztig_2026} Equation (8.19) we get
\begin{equation*}
    M = \lambda(U) = [p_{12} : p_{13} : p_{24} : p_{34}].
\end{equation*}
Since $U$ is Lagrangian we have $0 = (g e_1, g e_2) = p_{14} + p_{23}$. Thus if $M = [y_1 : y_2 : y_3 : y_4]$, the coordinates of $U$ via the Plücker map $\mathrm{Gr}(2, V) \to \mathbb P^5$ are of the form
\begin{equation*}
    [p_{12} : p_{13} : p_{14} : p_{23} : p_{24} : p_{34}] = [y_1 : y_2 : t : t : y_3 : y_4].
\end{equation*}
The Plücker relation gives only $t^2 = y_1y_4 + y_2y_3$. But since we also remember the line $L$, we can use the condition $L \subseteq U$ to obtain linear equations for $t$. Indeed let us write $L = [x_1 : x_2 : x_3 : x_4]$. The matrix with columns $g e_1$, $g e_2$ and $(x_1, x_2, x_3, x_4)^T$ has rank two, so its four minors of size three vanish. If we expand these minors we get 
\begin{equation*}
    t \begin{pmatrix} x_1 \\ x_2 \\ x_3 \\ x_4 \end{pmatrix} = \begin{pmatrix}
        x_2 y_2 + x_3 y_1\\
        x_1 y_3 + x_4 y_1\\
        x_1 y_4 + x_4 y_2\\
        x_2 y_4 + x_3 y_3
    \end{pmatrix}.
\end{equation*}
For instance on the open subset where $x_1 \not = 0$, multiplying the six Plücker coordinates of $U$ by $x_1$ gives
\begin{equation*}
    [x_1 y_1 : x_1 y_2 : x_2 y_2 + x_3 y_1 : x_2 y_2 + x_3 y_1 : x_1 y_3 : x_1 y_4].
\end{equation*}
These polynomials are homogeneous of degree one in the $x_i$ and of degree one in the $y_i$, and do not vanish simultaneously on this open subset. The other three equations give analogous formulas on the open subsets where $x_2$, $x_3$ or $x_4$ is nonzero. They agree on the overlaps since they recover the same plane $U$, and hence they define the inverse of \eqref{eq:c2-flags}.

By restriction of \eqref{eq:c2-flags} to $\overline X_G(s_2s_1)$ we therefore obtain an isomorphism
\begin{equation}\label{eq:c2-symmetric}
    \overline X_G(s_2s_1) \simeq \{(L, M) \in \mathbb P(V) \times \mathbb P(V) \mid M \subseteq \mu(L), L \subseteq \mu(M)\}.
\end{equation}
The mapping $\psi : (L, M) \mapsto (M, L)$ therefore defines an involution of $\overline X_G(s_2s_1)$. By \eqref{eq:c2-compositions} $\lambda$ and $\mu$ induce mutually inverse bijections between the rational Lagrangian planes and the rational lines. For every such plane $U$ and line $L$, the curve $\overline{C_{P(U)}}$ is given in \eqref{eq:c2-symmetric} by fixing the second coordinate at $\lambda(U)$, and $\overline{C_{P(L)}}$ by fixing the first coordinate at $L$. Hence
\begin{equation*}
    \psi(\overline{C_{P(U)}}) = \overline{C_{P(\lambda(U))}}, \qquad \psi(\overline{C_{P(L)}}) = \overline{C_{P(\mu(L))}}.
\end{equation*}
Thus $\psi$ preserves $D(s_2s_1)$ and exchanges lines and Lagrangian planes in $\mathscr B(G, F)$. In particular the action of $\psi$ is not induced from any element of $G^F$, and by cardinality we have 
\begin{equation*}
    \mathrm{Aut}_k(\overline X_G(s_2s_1), D(s_2s_1)) = G^F \rtimes \langle \psi \rangle.
\end{equation*}
To identify this semidirect product, we consider the homomorphism given by conjugation
\begin{equation*}
    \Theta : \mathrm{Aut}_k(\overline X_G(s_2s_1), D(s_2s_1)) \longrightarrow \mathrm{Aut}(G^F), \qquad a \longmapsto (g \mapsto aga^{-1}).
\end{equation*}
Since $G^F \simeq \mathfrak S_6$ has trivial center, $\Theta$ restricts to an isomorphism $G^F \xrightarrow{\sim} \mathrm{Inn}(G^F)$. It remains to determine $\Theta(\psi)$.

By the definition of $\lambda$ we have $\lambda(gU) = \tau(g)\lambda(U)$. Thus, in the description of \eqref{eq:c2-symmetric} the action of $G^F$ is given by
\begin{equation*}
    \forall g \in G^F, \qquad g \cdot (L, M) = (gL, \tau(g)M).
\end{equation*}
Since $\tau^2(g) = F(g) = g$ for every $g \in G^F$, we obtain
\begin{equation*}
    \forall g \in G^F, \qquad (\psi g \psi^{-1}) \cdot (L, M) = (\tau(g)L, gM) = \tau(g) \cdot (L, M).
\end{equation*}
Hence $\Theta(\psi) = \tau_{|G^F}$. Under the identification $G^F \simeq \mathfrak S_6$, this automorphism represents the nontrivial element of $\mathrm{Out}(\mathfrak S_6) \simeq \mathbb Z/2\mathbb Z$ according to \cite{gortz_deligne-lusztig_2026}, see the discussion just after the proof of Proposition 8.9. It follows that $\Theta$ is surjective, and since both groups have order $2|G^F| = 1440$, we conclude that $\Theta$ is an isomorphism, which proves the proposition.
\end{proof}

\bibliographystyle{amsplain}
\bibliography{biblio}

\end{document}